\documentclass{article}
\usepackage[margin=1in]{geometry}
\usepackage{amsmath}
\usepackage{amsfonts}
\usepackage{amssymb}
\usepackage{amsthm}
\usepackage{enumitem}
\usepackage{booktabs}
\usepackage{tabularx,array}
\usepackage{multirow}
\usepackage{colortbl}
\usepackage{makecell}
\usepackage{threeparttable}
\usepackage{caption}
\usepackage{graphicx}
\usepackage{placeins}
\usepackage{needspace}
\graphicspath{{figures/}}
\usepackage{algorithm}
\usepackage{algorithmic}
\usepackage[numbers,sort&compress]{natbib}
\usepackage{comment}
\usepackage{authblk}
\usepackage{xcolor}
\usepackage{hyperref}
\hypersetup{
    breaklinks,
    colorlinks,
    citecolor={green!50!black},
    linkcolor={green!50!black}
}
\usepackage[capitalize,nameinlink]{cleveref}
\newtheorem{assumption}{Assumption}
\newtheorem{remark}{Remark}
\newtheorem{theorem}{Theorem}
\newtheorem{lemma}{Lemma}
\newtheorem{proposition}{Proposition}
\newtheorem{corollary}{Corollary}
\newtheorem{definition}{Definition}
\crefname{assumption}{Assumption}{Assumptions}
\Crefname{assumption}{Assumption}{Assumptions}

\title{\textbf{
    Adaptive Variance-Reduced Stochastic Gradient Descent Ascent Algorithm for nonconvex--PL Minimax Optimization
}}

\author[1]{Yinuo Li}
\author[1]{Na Huang
}

\affil[1]{
    Department of Applied Mathematics, College of Science,
    China Agricultural University, Beijing, China.
}

\affil{
    E-mail: \texttt{lnuo@cau.edu.cn, hna@cau.edu.cn}
}

\date{}

\begin{document}
\maketitle

\begin{abstract}
We consider stochastic nonconvex--PL minimax optimization, where the objective function is nonconvex in the minimization variable and satisfies the Polyak-Łojasiewicz (PL) condition in the maximization variable. We propose a single-loop adaptive variance-reduced stochastic gradient descent-ascent algorithm (AdaVRSGDA) which combines recursive gradient estimation with coupled adaptive primal and dual stepsizes. The stepsizes exploit the accumulated squared norms of the gradient estimators together with the current iteration number, allowing the algorithm to operate without prior knowledge of the smoothness constant, the PL constant, the variance bound, or the total number of iterations. Under a uniform variance bound and the mean-square smoothness assumption on the stochastic gradient oracle, we establish an SFO complexity of $\widetilde O(\varepsilon^{-3})$ for finding approximate stationary points in terms of both the gradient of the objective envelope and the joint gradient of the minimax objective. These guarantees require neither globally bounded stochastic gradients nor an upper bound on the objective envelope, and are obtained without additional problem-dependent restrictions on the algorithmic parameters. Numerical experiments on synthetic nonconvex--PL minimax problems and machine learning applications demonstrate the competitive performance and robustness of AdaVRSGDA compared with existing adaptive and stochastic gradient methods.
\end{abstract}


\section{Introduction}
\label{sec:introduction}

Stochastic minimax optimization provides a unified framework for various machine learning applications, including robust learning and adversarial training \citep{Rafique2022,Madry2018}, as well as generative adversarial networks and their Wasserstein variants \citep{Goodfellow2014,Arjovsky2017,Gulrajani2017}. In this paper, we consider the following unconstrained stochastic minimax problem:
\begin{equation}
    \min_{x\in\mathbb R^{d_x}}\max_{y\in\mathbb R^{d_y}}f(x,y),\qquad
    f(x,y)=\mathbb E_\xi [F(x,y;\xi)],
    \label{eq:problem}
\end{equation}
where $x$ and $y$ denote the primal and dual variables, respectively, $\xi$ is drawn from an unknown distribution, and $F(x,y;\xi)$ is the sample objective function. For each $x$, we define the envelope function as
\[
    \Phi(x):=\max_{y\in\mathbb R^{d_y}}f(x,y).
\]
Assuming that the maximum is finite and attained, problem~\eqref{eq:problem} can be equivalently expressed as $\min_x\Phi(x)$. We focus on minimax problems in which $f$ is nonconvex in $x$ and satisfies a global Polyak-\L{}ojasiewicz (PL) condition with respect to $y$ (see, e.g., \cite{Karimi2016PL,Nouiehed2019PLGames} and \Cref{ass:dualPL} below). The PL condition is weaker than strong concavity and allows the objective to be nonconcave in $y$, thereby encompassing a broader class of nonconvex minimax problems \citep{Karimi2016PL,Nouiehed2019PLGames}. Under the smoothness and dual-PL assumptions considered in this paper, the envelope function $\Phi$ is continuously differentiable \citep{Nouiehed2019PLGames}. Our goal is to develop an efficient stochastic algorithm for finding a random point $(x,y)$ such that $\mathbb E[\|\nabla\Phi(x)\|]\leq\varepsilon$ and $\mathbb E[\|\nabla f(x,y)\|]\leq\varepsilon$.

A major challenge in solving \eqref{eq:problem} arises from the coupling between the primal and dual variables. As the primal variable $x$ changes, the inner maximization problem also changes, while progress in the outer minimization depends on the accuracy of the inner maximization. First-order algorithms for minimax optimization generally follow either a double-loop or a single-loop scheme. Double-loop algorithms perform multiple dual updates with the primal variable fixed before updating the primal variable using an approximate inner maximizer. \citet{Nouiehed2019PLGames} studied multistep gradient descent ascent (GDA) under a one-sided PL condition, while \citet{Jin2020MaxOracle} analyzed gradient descent with an approximate maximization oracle. In contrast, single-loop algorithms update the primal and dual variables within each iteration, without separately solving the inner maximization problem. \citet{Lin2020GDA} established nonasymptotic convergence guarantees for two-timescale GDA in nonconvex--strongly-concave and nonconvex--concave settings, with subsequent extensions provided by \citet{Lin2025Timescale}. \citet{Bot2023Alternating} studied alternating proximal gradient algorithms and their stochastic variants; \citet{ZhangXu2025FORMDA} proposed a first-order regularized momentum descent ascent (FORMDA) algorithm for stochastic nonconvex--concave problems; and \citet{Yang2022SingleLoop} analyzed alternating gradient descent ascent (AGDA) and its smoothed variants under a one-sided PL condition, allowing nonconcave dual objectives. Although single-loop algorithms avoid separate inner optimization loops, the current dual iterate may not closely approximate an inner maximizer. Consequently, their convergence analysis must account for how the dual variable tracks the solution of the changing inner maximization problem.

In stochastic settings, first-order algorithms estimate $\nabla f$ from samples rather than evaluate it exactly at every update. Stochastic approximation and its subsequent developments provide a foundation for optimization with noisy information \citep{Robbins1951,Nemirovski2009,Bottou2018}, but gradient noise makes it more difficult to find approximate stationary points. Variance-reduction algorithms improve the use of stochastic gradients by correcting estimates with reference gradients or gradient differences. The stochastic variance reduced gradient (SVRG) algorithm and the stochastic recursive gradient algorithm (SARAH) developed reference-point and recursive constructions, respectively \citep{Johnson2013,Nguyen2017}, while the stochastic path-integrated differential estimator (SPIDER) and SpiderBoost advanced variance-reduction analysis for nonconvex stochastic and finite-sum optimization \citep{Fang2018,Wang2019SpiderBoost}. For stochastic nonconvex minimization, the stochastic recursive momentum (STORM) algorithm recursively corrects its estimate using gradients evaluated at successive points with the same sample \citep{Cutkosky2019STORM}. For stochastic nonconvex--strongly-concave minimax optimization, \citet{Luo2020SREDA} proposed a stochastic recursive gradient descent ascent (SREDA) algorithm, obtaining a stochastic first-order oracle (SFO) complexity of $O(\kappa^3\varepsilon^{-3})$, where $\kappa$ is the corresponding condition number. \citet{Huang2022Acc} developed an accelerated first-order momentum descent ascent (Acc-MDA) algorithm, which achieves an SFO complexity of $\widetilde O(\kappa^{4.5}\varepsilon^{-3})$ without requiring large batches. These results demonstrate the computational benefits of recursive gradient estimation. In minimax optimization, however, estimation error depends on the displacement of both the primal and dual variables, so its control must be coupled with the analysis of stepsizes and dual tracking.

Stepsize selection is another central issue in stochastic minimax optimization. Adaptive algorithms use observed gradient information to adjust their updates. AdaGrad, Adam, and AMSGrad developed adaptive mechanisms based on accumulated gradients or moment estimates \citep{Duchi2011,Kingma2015,Reddi2018}. Nonconvex analyses of AdaGrad-Norm and generalized AdaGrad stepsizes further investigated adaptation to unknown smoothness and noise levels \citep{Ward2019,LiOrabona2019}. Nevertheless, applying adaptive rules separately to the primal and dual variables does not automatically provide a suitable ratio between their stepsizes. \citet{Yang2022NeAda} showed through a counterexample that GDA with adaptive stepsizes can diverge when the two variables evolve on unsuitable relative timescales, and proposed a nested adaptive (NeAda) framework to balance block progress through nested adaptive optimization and inner stopping criteria. \citet{Li2022TiAda} introduced a single-loop timescale adaptive (TiAda) algorithm, which adapts the timescale through accumulated gradient information, max coupling, and unequal exponents. \citet{Huang2023AdaGDA} used a unified adaptive-matrix framework to construct adaptive gradient descent ascent (AdaGDA) and variance-reduced adaptive gradient descent ascent (VR-AdaGDA) algorithms, combining adaptive metrics with momentum and variance reduction. The proximal alternating gradient descent ascent algorithm with a nonmonotone adaptive stepsize search (AGDA+) addresses nonconvex--strongly-concave problems without requiring prior knowledge of smoothness or strong-concavity constants \citep{Zhang2024AGDA}. These approaches advance adaptive minimax optimization through different mechanisms, with distinct assumptions and parameter choices.

Adaptive recursive variance reduction has also been studied for stochastic nonconvex minimization. STORM+ adaptively chooses stepsizes and recursion weights to reduce reliance on problem-dependent constants \citep{Levy2021}. META-STORM extends this framework by removing the bounded-function-value assumption used in the STORM+ analysis \citep{Liu2022MetaStorm}. Its variant with a nonadaptive recursion weight (META-STORM-NA) uses time-dependent recursion weights under finite variance and mean-square smoothness. More recently, \citet{Jiang2024AdaStorm} proposed an adaptive STORM (Ada-STORM) algorithm, which achieves the optimal convergence rate under finite variance and mean-square smoothness without requiring globally bounded stochastic gradients or bounded function values. These developments provide useful insights into adaptive variance reduction under weaker assumptions. Their extension to minimax optimization, however, requires additional consideration of the interaction between recursive gradient estimation and the primal and dual updates.

In the minimax setting, \citet{Yang2020PL} studied the global convergence of AGDA under a two-sided PL condition. When only the dual objective satisfies the PL condition, the stochastic alternating gradient descent ascent (Stoc-AGDA) and stochastic smoothed alternating gradient descent ascent (Stochastic Smoothed-AGDA) algorithms proposed by \citet{Yang2022SingleLoop} assume smoothness of $f$ and unbiased finite-variance gradients, with a leading accuracy dependence of $\varepsilon^{-4}$ in the complexity of attaining expected stationarity. These results do not require same-sample mean-square smoothness. \citet{Huang2025AdaMSGDA} introduced momentum-based stochastic gradient descent ascent (MSGDA) and adaptive momentum-based stochastic gradient descent ascent (AdaMSGDA), incorporating recursive variance reduction into nonconvex--PL optimization and obtaining $\widetilde O(\varepsilon^{-3})$ complexity under a common sample-wise gradient smoothness condition. AdaMSGDA supports adaptive metrics, but its convergence guarantees require parameter ranges involving the smoothness constant, the PL constant, and metric spectral bounds. \citet{Wang2026VRGDA} also studied variance-reduced gradient descent ascent (VRGDA) for stochastic nonconvex--PL problems. The adaptive filtered momentum (AdaFM) algorithm \citep{Pan2025AdaFM} further reduces the dependence on problem-dependent parameters in stochastic minimax optimization. However, its convergence analysis relies on uniform sample-wise smoothness, globally bounded stochastic gradients, and an upper bound on the envelope. Despite these advances, achieving an SFO complexity of $\widetilde O(\varepsilon^{-3})$ under weaker assumptions while avoiding dependence on problem-dependent constants remains a challenging task.
A comparison of representative algorithms in terms of their assumptions, adaptivity, and SFO complexity is presented in \Cref{tab:intro_comparison}.

\begin{table}[t]
    \centering
    \begin{threeparttable}
        \caption{Comparison of representative algorithms for stochastic nonconvex minimax optimization.}
        \label{tab:intro_comparison}
        \small
        \setlength{\tabcolsep}{2pt}
        \renewcommand{\arraystretch}{1.25}
        \begin{tabular*}{\textwidth}{@{\extracolsep{\fill}}lccccccc@{}}
            \toprule
            Algorithm
            & \makecell[c]{Adaptive\\stepsize}
            & \makecell[c]{Dual\\assumption}
            & \makecell[c]{No uniform\\SW}
            & \makecell[c]{No gradient\\bound}
            & \makecell[c]{No envelope\\upper bound}
            & \makecell[c]{Parameter-\\free}
            & \makecell[c]{SFO\\complexity}\\
            \midrule
            Stoc-AGDA \citep{Yang2022SingleLoop}
            & $\times$ & PL & $\checkmark$ & $\checkmark$ & $\checkmark$ & $\times$
            & $O(\varepsilon^{-4})$\\
            Smoothed-AGDA \citep{Yang2022SingleLoop}
            & $\times$ & PL & $\checkmark$ & $\checkmark$ & $\checkmark$ & $\times$
            & $\widetilde O(\varepsilon^{-4})$\\
            TiAda \citep{Li2022TiAda}
            & $\checkmark$ & SC & $\checkmark$ & $\times$ & $\times$ & $\checkmark$
            & $O(\varepsilon^{-(4+\delta)})$\\
            AdaMSGDA \citep{Huang2025AdaMSGDA}
            & $\checkmark$ & PL & $\times$ & $\checkmark$ & $\checkmark$ & $\times$
            & $\widetilde O(\varepsilon^{-3})$\\
            \addlinespace[2pt]
            \textbf{Ours}
            & $\checkmark$ & PL & $\checkmark$ & $\checkmark$ & $\checkmark$ & $\checkmark$
            & $\widetilde O(\varepsilon^{-3})$\\
            \bottomrule
        \end{tabular*}
        \begin{tablenotes}[flushleft]
            \footnotesize
            \item[] \textbf{Note.} $\checkmark$ and $\times$ indicate the presence and absence of the listed property, respectively. SC denotes strong concavity, and SW denotes sample-wise smoothness with a common Lipschitz constant. Parameter-free means that no prior knowledge of problem-dependent constants is required. Gradient bounds refer to global bounds on stochastic gradients. The complexity bounds correspond to the respective stationarity measures. The bound for Smoothed-AGDA follows from Corollary~4.1 of \citet{Yang2022SingleLoop}. For TiAda, $\delta>0$, and additional second-order Lipschitz continuity is required.
        \end{tablenotes}
    \end{threeparttable}
\end{table}

Extending adaptive variance reduction from stochastic minimization to nonconvex--PL minimax optimization requires accounting for the interaction between gradient estimation and primal--dual updates. The primal direction is affected by both estimation error and incomplete inner maximization, while the movement of both variables influences subsequent gradient estimates. These challenges motivate the following question:

\begin{center}
\begingroup
\setlength{\fboxsep}{8pt}
\fbox{\parbox{\dimexpr\linewidth-2\fboxsep-2\fboxrule\relax}{\itshape
Can we develop an adaptive variance-reduced algorithm for stochastic nonconvex--PL minimax optimization that achieves an SFO complexity of $\widetilde O(\varepsilon^{-3})$ under weaker assumptions, without prior knowledge of problem-dependent constants or the total number of iterations?
}}
\endgroup
\end{center}

We answer this question by proposing an adaptive variance-reduced stochastic gradient descent ascent (AdaVRSGDA) algorithm. The algorithm combines recursive gradient estimation with adaptive primal and dual stepsizes. Our main contributions are summarized as follows.

\begin{itemize}
    \item \textbf{Adaptive algorithm design.} We propose a single-loop adaptive variance-reduced stochastic gradient descent-ascent algorithm, termed AdaVRSGDA, for nonconvex--PL minimax optimization. The algorithm integrates recursive gradient estimation with coupled adaptive stepsizes that exploit both the accumulated squared norms of the gradient estimators and the current iteration number. It requires no prior knowledge of the smoothness constant, the PL constant, the variance bound, or the total number of iterations, and operates without restarting.

    \item \textbf{Convergence under weaker assumptions.} We establish an SFO complexity of $\widetilde O(\varepsilon^{-3})$ without imposing additional problem-dependent restrictions on the algorithmic parameters. Our convergence analysis requires only a uniform variance bound and mean-square smoothness of the stochastic gradient oracle, without assuming globally bounded stochastic gradients or an upper bound on the objective envelope. Furthermore, it provides convergence guarantees for both the envelope gradient and the joint gradient of the minimax objective.

    \item \textbf{Numerical validation.} We conduct numerical experiments on synthetic nonconvex--PL minimax problems and machine learning applications, comparing AdaVRSGDA with TiAda, Stoc-AGDA, Smoothed-AGDA, and AdaMSGDA with diagonal RMS scaling in terms of convergence speed and solution accuracy.  We also evaluate its performance under various noise conditions, problem dimensions, and  initializations, with the results demonstrating its competitive performance and robustness.
\end{itemize}

\Cref{sec:algorithm} develops the recursive gradient estimator and adaptive stepsizes of AdaVRSGDA. \Cref{sec:convergence} states the assumptions and establishes the convergence guarantees. \Cref{sec:experiments} evaluates the algorithm numerically, and \Cref{sec:conclusion} concludes with a discussion of the main findings and future directions.

\paragraph{Notation.}
All norms and inner products are Euclidean. We write $z=(x,y)$ for the joint variable and $\nabla f(z)=(\nabla_x f(z),\nabla_y f(z))$ for its gradient. We use $\mathbb E$ and $\mathbb E_t$ to denote expectation and conditional expectation, respectively. For any condition $\mathcal A$, we denote its indicator function by $\mathbf{1}_{\{\mathcal A\}}$.  The notation $O(\cdot)$ hides constants independent of the number of iterations $T$ and target accuracy $\varepsilon$. The notation $\widetilde O(\cdot)$ additionally suppresses logarithmic factors, and $\log$ denotes the natural logarithm.

\section{AdaVRSGDA: Adaptive Variance-Reduced Stochastic Gradient Descent Ascent Algorithm}
\label{sec:algorithm}

In this section, we propose an adaptive variance-reduced stochastic gradient descent ascent algorithm (AdaVRSGDA) for solving \eqref{eq:problem}. The algorithm is designed to achieve a stochastic first-order oracle (SFO) complexity of $\widetilde{\mathcal O}(\varepsilon^{-3})$ without prior knowledge of problem-dependent constants or the total number of iterations.

A key challenge in stochastic minimax optimization arises from the coupling between the primal and dual updates. In single-loop gradient descent ascent algorithms, the primal update from $x_t$ to $x_{t+1}$ relies on the current dual iterate $y_t$ rather than an exact solution of the inner maximization problem. Consequently, the partial gradient $\nabla_x f(x_t,y_t)$ generally differs from the envelope gradient $\nabla\Phi(x_t)$. The use of stochastic gradient estimates further introduces an error in approximating $\nabla_x f(x_t,y_t)$. To characterize these two sources of error, let $d_t=(w_t,v_t)$ denote the joint gradient estimate at $z_t=(x_t,y_t)$, where $w_t$ and $v_t$ estimate $\nabla_x f(z_t)$ and $\nabla_y f(z_t)$, respectively. Then the error in the primal direction can be written as
\[
    w_t-\nabla\Phi(x_t)
    =[w_t-\nabla_x f(z_t)]
    +[\nabla_x f(z_t)-\nabla\Phi(x_t)].
\]
The first term represents the stochastic gradient estimation error, whereas the second arises from incomplete inner maximization.

To mitigate the variance of stochastic gradient estimates, we employ a STORM-type recursive estimator \citep{Cutkosky2019STORM}, which exploits the correlation between stochastic gradients at consecutive iterates to achieve variance reduction at a low per-iteration computational cost. Specifically, given consecutive iterates $z_t$ and $z_{t+1}$, we draw a fresh sample $\xi_{t+1}$ independently of the preceding history and update the joint gradient estimator recursively as
\begin{equation}
    d_{t+1}=G(z_{t+1};\xi_{t+1})
    +(1-\beta_t)[d_t-G(z_t;\xi_{t+1})],
    \label{eq:storm}
\end{equation}
where $G(z;\xi)$ denotes a stochastic estimate of $\nabla f(z)$ and $\beta_t\in(0,1]$ is the recursion weight. By using the same sample $\xi_{t+1}$ to evaluate the stochastic gradients at the two consecutive iterates, the estimator leverages their difference to refine the previous gradient estimate. 

In the original STORM algorithm \citep{Cutkosky2019STORM}, the stepsize and recursion weight depend on prior knowledge of the smoothness constant and an upper bound on the stochastic gradient norm. To eliminate this parameter dependence while obtaining optimal convergence guarantees under weaker assumptions, \citet[Section~3.2]{Jiang2024AdaStorm} develop Ada-STORM for stochastic nonconvex minimization. Its adaptive stepsize rule can be equivalently written as
\[
    \eta_t=T^{-1/3}\min\{1,(\textstyle\sum_{i=1}^t\|\widehat v_i\|^2/T^{1/3})^{-\alpha}\},
\]
where $T$ is the total number of iterations, $0<\alpha<1/3$, and $\widehat v_i$ denotes the recursive gradient estimator in Ada-STORM. This rule imposes an upper bound on the stepsize and adapts it according to the accumulated squared norms of the gradient estimates. However, Ada-STORM is developed for single-variable stochastic minimization and does not account for the interaction between primal and dual updates in minimax optimization. In particular, since each primal update changes the inner maximization problem, effective dual tracking requires an appropriate balance between the two update scales.

To address this issue, we follow the max-coupled construction of \citet{Li2022TiAda} and initialize $S_0^x=S_0^y=1$, with
\begin{equation}
    S_t^x=S_{t-1}^x+\|w_t\|^2,\qquad
    S_t^y=S_{t-1}^y+\|v_t\|^2,\qquad
    M_t=\max\{S_t^x,S_t^y\}.
    \label{eq:energy}
\end{equation}
We then construct the primal and dual stepsizes based on $M_t$ and $S_t^y$, respectively, using distinct fixed exponents satisfying $0<a_y<a_x\leq 1/2$. This design allows the primal stepsize to account for the accumulated gradient information from both variables, while the dual stepsize adapts to the dual gradient history. The unequal exponents provide additional flexibility in regulating the relative update scales, thereby facilitating the balance between primal progress and dual tracking.

Furthermore, to eliminate the need for prior knowledge of the total iteration number $T$, we adopt an alternative to the doubling trick with restarts used in Ada-STORM \citep[Section~3.3]{Jiang2024AdaStorm}. Specifically, we replace $T$ with the current iteration number $t$ in the stepsize formulas. This allows the algorithm to operate without specifying the total iteration budget in advance or restarting the iterations. Accordingly, we develop the following adaptive stepsize rules for the primal and dual updates:
\begin{equation}
    p_t=t^{-1/3}\min\{1,(M_t/t^{1/3})^{-a_x}\},
    \label{eq:primalstep}
\end{equation}
and
\begin{equation}
    q_t=t^{-1/3}\min\{1,(S_t^y/t^{1/3})^{-a_y}\}.
    \label{eq:dualstep}
\end{equation}
Unlike the single-variable adaptive stepsize rule in Ada-STORM, our primal-dual design employs different accumulation terms and unequal exponents to account for the interaction between the primal and dual updates.

With the adaptive stepsizes $p_t$ and $q_t$, we update the primal and dual variables simultaneously as follows:
\begin{equation}
    x_{t+1}=x_t-p_tw_t,\qquad
    y_{t+1}=y_t+q_tv_t,
    \label{eq:update}
\end{equation}
where $w_t$ and $v_t$ are the corresponding stochastic gradient estimates generated by the recursion in \eqref{eq:storm}. We set the time-dependent recursion weight to $\beta_t=t^{-2/3}$, following similar choices in adaptive variance reduction algorithms \citep{Liu2022MetaStorm,Pan2025AdaFM}. With these choices, neither the adaptive stepsizes nor the recursion weight requires prior knowledge of problem-dependent constants or the total iteration number. The resulting single-loop algorithm, termed AdaVRSGDA, is summarized in \Cref{alg:C1}.

\begin{algorithm}[H]
\caption{Adaptive Variance-Reduced Stochastic Gradient Descent Ascent (AdaVRSGDA)}
\label{alg:C1}
\begin{algorithmic}[1]
\REQUIRE Initial point $z_1$, fixed exponents $a_x,a_y$ satisfying $0<a_y<a_x\leq1/2$
\STATE $S_0^x=S_0^y=1$; draw $\xi_1$ and set $d_1=(w_1,v_1)=G(z_1;\xi_1)$
\FOR{$t=1,2,\ldots$}
\STATE Update $S_t^x,S_t^y,M_t$ by \eqref{eq:energy}
\STATE Set $\beta_t=t^{-2/3}$ and compute $p_t,q_t$ by \eqref{eq:primalstep}--\eqref{eq:dualstep}
\STATE Update both blocks by \eqref{eq:update}
\STATE Draw an independent $\xi_{t+1}$ and apply \eqref{eq:storm}
\ENDFOR
\end{algorithmic}
\end{algorithm}

\begin{remark}
For any prescribed iteration budget $T\geq 1$, the algorithm outputs $z_\tau=(x_\tau,y_\tau)$, where $\tau$ is drawn uniformly at random from ${1,\ldots,T}$, independently of all samples used by the algorithm.
\end{remark}

\section{Convergence analysis}
\label{sec:convergence}

In this section, we present the convergence guarantees and SFO complexity of AdaVRSGDA. Although AdaVRSGDA draws on the adaptive strategies of Ada-STORM \citep{Jiang2024AdaStorm}, TiAda \citep{Li2022TiAda}, and AdaMSGDA \citep{Huang2025AdaMSGDA}, the existing convergence analyses cannot be directly extended to our setting due to the intricate interplay among the coupled adaptive stepsizes, recursive gradient estimation, and dual optimality gap. To address these challenges, we develop a new convergence analysis framework tailored to AdaVRSGDA. Specifically, we derive novel cumulative bounds (\Cref{prop:threshold}) by exploiting the properties of $M_t$ and $S_t^y$ and their relationships with $t^{1/3}$, and establish one-step estimates (\Cref{lem:estimator,lem:descent,lem:tracking}) for the recursive gradient estimation error and the dual optimality gap. These results are then incorporated into a unified Lyapunov analysis (\Cref{sec:Lyapunov}), leading to the stationarity guarantees and SFO complexity stated in \Cref{thm:main}. We begin with the required assumptions and preliminary results.

\subsection{Assumptions and preliminaries}\label{sec:preliminaries}

Throughout this section, the problem~\eqref{eq:problem} is assumed to comply with the following requirements.

\begin{assumption}\label{ass:smoothness}
The objective function $f$ is continuously differentiable with an $L$-Lipschitz continuous gradient for some constant $L>0$, that is, 
\[
\left\lVert \nabla f(z)-\nabla f(z')\right\rVert\le L\left\lVert z-z'\right\rVert\qquad\text{for all }z,z',
\]
which implies that
\[-\frac{L}{2}\|z'-z\|^2
    \le f(z')-f(z)-\langle\nabla f(z),z'-z\rangle
    \le \frac{L}{2}\|z'-z\|^2.
\]
\end{assumption}

\begin{assumption}\label{ass:dualPL}
For every $x$, the maximum $\Phi(x)$ is finite and attained. Moreover, there exists a constant $\mu>0$ such that $f(x,\cdot)$ satisfies the global Polyak-\L{}ojasiewicz (PL) condition for maximization \citep{Karimi2016PL,Nouiehed2019PLGames}:
\begin{equation}
\left\lVert \nabla_y f(x,y)\right\rVert^2
\ge 2\mu[\Phi(x)-f(x,y)],
\qquad \text{for all }x,y.
\label{eq:PL}
\end{equation}
Finally, the envelope function $\Phi$ is bounded below, namely, $\Phi_*:=\inf_x\Phi(x)>-\infty$.
\end{assumption}

\begin{assumption}\label{ass:stochastic}
The stochastic gradient oracle $G(z;\xi)$ is jointly measurable and supports gradient evaluations at different points using the same sample. The samples $\{\xi_t\}_{t\geq 1}$ are independent and identically distributed (i.i.d.). Moreover, there exists a constant $\sigma\geq 0$ such that, for all $z,z'$, the following conditions hold:

~{\rm (i)}~Unbiasedness: $\displaystyle \mathbb{E}[G(z;\xi)]=\nabla f(z)$;

\,{\rm (ii)}~Bounded variance: $\displaystyle \mathbb{E}[\,\left\lVert G(z;\xi)-\nabla f(z)\right\rVert^2\,]\le\sigma^2$;

{\rm (iii)}~Mean-square smoothness: $\displaystyle \mathbb{E}[\,\left\lVert G(z;\xi)-G(z';\xi)\right\rVert^2\,]\le L^2\left\lVert z-z'\right\rVert^2$, where $L$ is the constant in \Cref{ass:smoothness}.
\end{assumption}

We next establish some basic properties of the dual problem and the envelope function. For each $x$, define
\[
\mathcal Y^*(x):=\operatorname*{arg\,max}_{u\in\mathbb R^{d_y}}f(x,u)
\]
as the set of dual maximizers. Under \Cref{ass:smoothness,ass:dualPL}, this set is nonempty and closed.

\begin{lemma}[{\citealp[Appendix~A]{Karimi2016PL}}]\label{lem:PLbounds}
Under \Cref{ass:smoothness,ass:dualPL}, for any $(x,y)$, let $y^*$ denote the Euclidean projection of $y$ onto $\mathcal Y^*(x)$, that is,
\[
y^*\in\operatorname*{arg\,min}_{u\in\mathcal Y^*(x)}\|u-y\|^2.
\]
Then, the following error bound (EB) and quadratic growth (QG) inequalities hold:
\begin{align*}
EB:\qquad \|\nabla_y f(x,y)\|&\ge\mu\|y-y^*\|,  \\
QG:\quad \Phi(x)-f(x,y)&\ge\frac\mu2\|y-y^*\|^2.  
\end{align*}
\end{lemma}

\begin{lemma}[{\citealp[Lemma~A.5]{Nouiehed2019PLGames}}]\label{lem:geometry}
Under \Cref{ass:smoothness,ass:dualPL}, the envelope $\Phi$ is continuously differentiable, and its gradient is given by
\[
\nabla\Phi(x)=\nabla_x f(x,y^*),\qquad \text{for any }y^*\in\mathcal Y^*(x).
\]
Furthermore, $\Phi$ is $L_\Phi$-smooth, where $L_\Phi:=L(1+L/\mu)$. Thus, for all $x,x'$, it holds that
$$\|\nabla\Phi(x')-\nabla\Phi(x)\|\le L_\Phi\|x'-x\|,$$
and
\begin{equation}\label{eq:envelopedescent}
    \Phi(x')\le\Phi(x)+\langle\nabla\Phi(x),x'-x\rangle+\frac{L_\Phi}{2}\|x'-x\|^2.
\end{equation}
\end{lemma}

For any $(x,y)$, let $y^*$ be a projection of $y$ onto $\mathcal Y^*(x)$ defined in \Cref{lem:PLbounds}. Using the QG inequality in \Cref{lem:PLbounds}, the gradient identity in \Cref{lem:geometry}, and \Cref{ass:smoothness}, we obtain
\begin{equation}
\|\nabla_x f(x,y)-\nabla\Phi(x)\|^2
=\|\nabla_x f(x,y)-\nabla_x f(x,y^*)\|^2
\le L^2\|y-y^*\|^2
\le\frac{2L^2}{\mu}[\Phi(x)-f(x,y)].
\label{eq:envelopeerror}
\end{equation}

\subsection{Stepsize properties and one-step estimates}\label{sec:onestep}

In this subsection, we provide some useful properties of the adaptive stepsizes and derive the one-step estimates. We first present several bounds on the stepsizes that will be used in the subsequent analysis.

\begin{lemma}\label{lem:steps}
For $0<a_y<a_x\le 1/2$, the stepsizes $p_t$ and $q_t$ are nonincreasing and satisfy the following bounds:
\begin{equation}
    0<p_t\le q_t\le t^{-1/3}\le1.
    \label{eq:steporder}
\end{equation}
Moreover, whenever $M_t\ge t^{1/3}$, their ratio satisfies
\begin{equation}
    \frac{p_t}{q_t}\le(M_t/t^{1/3})^{-(a_x-a_y)}.
    \label{eq:relative}
\end{equation}
\end{lemma}

\begin{proof}
It follows from \eqref{eq:energy} that $S_t^x$, $S_t^y$, and $M_t$ are nondecreasing. Rewriting \eqref{eq:primalstep}, we obtain
\[
    p_t=\min\{t^{-1/3},\ t^{-(1-a_x)/3}M_t^{-a_x}\}.
\]
Since $M_t$ is nondecreasing and $0<a_x\le1/2$, both terms in the minimum are nonincreasing in $t$. Thus, $p_t$ is nonincreasing. The same argument applies to \eqref{eq:dualstep}, showing that $q_t$ is also nonincreasing. 

Note that $S_t^y\le M_t$ and $a_y<a_x$. It then follows from \eqref{eq:primalstep} and \eqref{eq:dualstep} that
\[
    \frac{p_t}{q_t}
    =\frac{\bigl(\max\{1,S_t^y/t^{1/3}\}\bigr)^{a_y}}
    {\bigl(\max\{1,M_t/t^{1/3}\}\bigr)^{a_x}}
    \le\bigl(\max\{1,M_t/t^{1/3}\}\bigr)^{-(a_x-a_y)}
    \le1.
\]
Combined with $q_t\le t^{-1/3}\le1$ for $t\ge1$, it gives \eqref{eq:steporder}. Furthermore, if $M_t\ge t^{1/3}$, then $\max\{1,M_t/t^{1/3}\}=M_t/t^{1/3}$, which immediately yields \eqref{eq:relative}.
\end{proof}

The following proposition establishes cumulative bounds on the weighted gradient estimates and the recursion term.

\begin{proposition}\label{prop:threshold}
For any fixed $H_x,H_y\ge1$ and $T\ge1$, the following bounds hold:
\[
    \begin{aligned}
        \sum_{t=1}^T p_t\|w_t\|^2
        \mathbf{1}_{\{M_t<H_xt^{1/3}\}}
        &\le H_x\log(H_xT^{1/3}),\\
        \sum_{t=1}^T q_t\|v_t\|^2
        \mathbf{1}_{\{S_t^y<H_yt^{1/3}\}}
        &\le H_y\log(H_yT^{1/3}),\\
        \sum_{t=1}^T q_t\beta_t
        &\le1+\log T.
    \end{aligned}
\]
\end{proposition}

\begin{proof}
Let $I_T:=\{t\in\{1,\ldots,T\}:M_t<H_xt^{1/3}\}$. For $t\in I_T$, we have $S_t^x\le M_t<H_xt^{1/3}\le H_xT^{1/3}$ and $p_t\le t^{-1/3}<H_x/S_t^x$. 
Since $S_0^x=1$ and $S_t^x$ is nondecreasing, the intervals $[S_{t-1}^x,S_t^x]$ with $t\in I_T$ have disjoint interiors and are all contained in $[1,H_xT^{1/3}]$ by the definition of $I_T$.
Using $\|w_t\|^2=S_t^x-S_{t-1}^x$, as given in \eqref{eq:energy}, together with $1/u\ge1/S_t^x$ for $u\in[S_{t-1}^x,S_t^x]$, we get
\[
    \begin{aligned}
        \sum_{t=1}^T p_t\|w_t\|^2
        \mathbf{1}_{\{M_t<H_xt^{1/3}\}}
        &\quad\le H_x\sum_{t\in I_T}
        \frac{S_t^x-S_{t-1}^x}{S_t^x}
        \quad\le H_x\sum_{t\in I_T}
        \int_{S_{t-1}^x}^{S_t^x}\frac{du}{u}\\
        &\quad\le H_x\int_1^{H_xT^{1/3}}\frac{du}{u}
        =H_x\log(H_xT^{1/3}).
    \end{aligned}
\]
The second bound follows analogously, using $\|v_t\|^2=S_t^y-S_{t-1}^y$ and the fact that $q_t\le t^{-1/3}<H_y/S_t^y$ whenever $S_t^y<H_yt^{1/3}$. 

Finally, recalling that $q_t\le t^{-1/3}$ and $\beta_t=t^{-2/3}$, we obtain
\[
    \sum_{t=1}^T q_t\beta_t
    \le\sum_{t=1}^T\frac1t
    \le1+\log T.
\]
This completes the proof.
\end{proof}

For $t\ge1$, define the gradient estimation error $e_t:=d_t-\nabla f(z_t)$. Let $\mathcal F_t:=\sigma(\xi_1,\ldots,\xi_t)$ be the $\sigma$-algebra generated by the samples up to iteration $t$, and let $\mathbb E_t[\cdot]:=\mathbb E[\cdot\mid\mathcal F_t]$ denote the corresponding conditional expectation. By the initialization and the update rules in \eqref{eq:storm}, \eqref{eq:energy}--\eqref{eq:update}, the iterates $z_t,z_{t+1}$, the gradient estimator $d_t$, and the stepsizes $p_t,q_t$ are all $\mathcal F_t$-measurable. Moreover, \Cref{ass:stochastic} ensures that $\xi_{t+1}$ is independent of $\mathcal F_t$.

\begin{lemma}\label{lem:estimator}
Under \Cref{ass:stochastic}, for every $t\ge1$,
\begin{equation}
    \mathbb E_t[\,\|e_{t+1}\|^2\,]
    \le(1-\beta_t)\|e_t\|^2
    +2L^2(p_t^2\|w_t\|^2+q_t^2\|v_t\|^2)
    +2\beta_t^2\sigma^2.
    \label{eq:error}
\end{equation}
\end{lemma}

\begin{proof}
The definition of $e_t$ and \eqref{eq:storm} give
\[
    \begin{aligned}
        &e_{t+1}
        =d_{t+1}-\nabla f(z_{t+1})\\
        &=G(z_{t+1};\xi_{t+1})
        +(1-\beta_t)[d_t-G(z_t;\xi_{t+1})]
        -\nabla f(z_{t+1})\\
        &=(1-\beta_t)e_t
        +[G(z_{t+1};\xi_{t+1})-G(z_t;\xi_{t+1})
        -\nabla f(z_{t+1})+\nabla f(z_t)]
        +\beta_t[G(z_t;\xi_{t+1})-\nabla f(z_t)].
    \end{aligned}
\]
Since $z_t$ and $z_{t+1}$ are $\mathcal F_t$-measurable and $\xi_{t+1}$ is independent of $\mathcal F_t$, the unbiasedness condition in \Cref{ass:stochastic} implies that
\[
    \begin{aligned}
        &\mathbb E_t[\,
        G(z_{t+1};\xi_{t+1})-G(z_t;\xi_{t+1})
        -\nabla f(z_{t+1})+\nabla f(z_t)\,]=0,\\
        &\mathbb E_t[\,
        G(z_t;\xi_{t+1})-\nabla f(z_t)\,]=0.
    \end{aligned}
\]
Noting that $e_t$ is also $\mathcal F_t$-measurable and applying $\|a+b\|^2\le2\|a\|^2+2\|b\|^2$, we obtain
    \begin{align}
        &\mathbb E_t[\,\|e_{t+1}\|^2\,]\nonumber\\
        &={}(1-\beta_t)^2\|e_t\|^2
        +\mathbb E_t\Bigl[\bigl\|G(z_{t+1};\xi_{t+1})-G(z_t;\xi_{t+1})
        -\nabla f(z_{t+1})+\nabla f(z_t)
        +\beta_t[G(z_t;\xi_{t+1})-\nabla f(z_t)]\bigr\|^2\Bigr]\nonumber\\
        &\le{}(1-\beta_t)^2\|e_t\|^2
        +2\mathbb E_t\Bigl[\bigl\|G(z_{t+1};\xi_{t+1})
        -G(z_t;\xi_{t+1})
        -\nabla f(z_{t+1})+\nabla f(z_t)\bigr\|^2\Bigr]\nonumber\\
        &\quad~ +2\beta_t^2\mathbb E_t
        [\,\|G(z_t;\xi_{t+1})-\nabla f(z_t)\|^2\,].\label{eq:err-1}
    \end{align}
Using the conditional variance identity $\mathbb E_t[\,\|X-\mathbb E_t[X]\|^2\,]=\mathbb E_t[\|X\|^2]-\|\mathbb E_t[X]\|^2$ with $X=G(z_{t+1};\xi_{t+1})-G(z_t;\xi_{t+1})$, together with the conditional unbiasedness and mean-square smoothness conditions in \Cref{ass:stochastic}, we have
\[
    \begin{aligned}
        &\mathbb E_t\Big[\|G(z_{t+1};\xi_{t+1})-G(z_t;\xi_{t+1})
        -\nabla f(z_{t+1})+\nabla f(z_t)\|^2\Big]\\
        &=\mathbb E_t\Big[\|G(z_{t+1};\xi_{t+1})
        -G(z_t;\xi_{t+1})\|^2\Big]
        -\|\nabla f(z_{t+1})-\nabla f(z_t)\|^2\\
        &\le L^2\|z_{t+1}-z_t\|^2.
    \end{aligned}
\]
This, along with the fact that 
$\mathbb E_t\|G(z_t;\xi_{t+1})-\nabla f(z_t)\|^2\le\sigma^2$, which follows from the bounded variance condition in \Cref{ass:stochastic}, and \eqref{eq:err-1}, leads to 
\[
    \begin{aligned}
        &\mathbb E_t[\,\|e_{t+1}\|^2\,]
        \le{}(1-\beta_t)^2\|e_t\|^2
        +2L^2\|z_{t+1}-z_t\|^2
        +2\beta_t^2\sigma^2\\
        &\le{}(1-\beta_t)\|e_t\|^2
        +2L^2(p_t^2\|w_t\|^2+q_t^2\|v_t\|^2)
        +2\beta_t^2\sigma^2,
    \end{aligned}
\]
where the second inequality follows from $0<\beta_t\le1$ and \eqref{eq:update}. This proves \eqref{eq:error}. 
\end{proof}

The preceding estimate yields the following weighted bound on the gradient estimation error.

\begin{corollary}\label{cor:weightederror}
Suppose that \Cref{ass:stochastic} holds and that the iterates are generated by \Cref{alg:C1} with $0<a_y<a_x\le 1/2$. Then, for all $t\ge 1$,
\begin{equation}
    \mathbb E_t\left[
        \frac{q_{t+1}}{\beta_{t+1}}\|e_{t+1}\|^2
        -\frac{q_t}{\beta_t}\|e_t\|^2
    \right]
    \le-\frac{q_t}{3}\|e_t\|^2
    +\frac{4L^2q_t}{\beta_t}
    \left(p_t^2\|w_t\|^2+q_t^2\|v_t\|^2\right)
    +4q_t\beta_t\sigma^2.
    \label{eq:weightederror}
\end{equation}
\end{corollary}

\begin{proof}
Let $r_t:=[(t+1)/t]^{2/3}$. By the monotonicity of $q_t$ shown in \Cref{lem:steps} and the definition $\beta_t=t^{-2/3}$, we derive
\[
    \frac{q_{t+1}}{\beta_{t+1}}
    =(t+1)^{2/3}q_{t+1}
    \le(t+1)^{2/3}q_t
    =r_t\frac{q_t}{\beta_t}.
\]
Since $q_t/\beta_t$ is $\mathcal F_t$-measurable, taking conditional expectations and applying \eqref{eq:error} yield
\begin{align}
    &\mathbb E_t\left[
        \frac{q_{t+1}}{\beta_{t+1}}\|e_{t+1}\|^2
        -\frac{q_t}{\beta_t}\|e_t\|^2
    \right]
    \le r_t\frac{q_t}{\beta_t}
    \mathbb E_t[\,\|e_{t+1}\|^2\,]
        -\frac{q_t}{\beta_t}\|e_t\|^2\nonumber\\
    &\le\frac{q_t}{\beta_t}
    [r_t(1-\beta_t)-1]\|e_t\|^2
    +\frac{2r_tL^2q_t}{\beta_t}
    (p_t^2\|w_t\|^2+q_t^2\|v_t\|^2)
    +2r_tq_t\beta_t\sigma^2.\label{eq:estimate-1}
\end{align}
Note that, by the concavity of $u\mapsto u^{2/3}$, we have $(1+s)^{2/3}\le1+2s/3$ for all $s\ge0$. Setting $s=1/t$, it follows that
\[
    r_t=\left(1+\frac1t\right)^{2/3}
    \le1+\frac{2}{3t}\le2.
\]
This, along with $1/t\le\beta_t\le1$, implies that
\[
    r_t(1-\beta_t)-1
    \le\left(1+\frac{2}{3t}\right)(1-\beta_t)-1
    \le-\beta_t+\frac{2}{3t}
    \le-\frac{\beta_t}{3}.
\]
Substituting these estimates into \eqref{eq:estimate-1} gives \eqref{eq:weightederror}. 
\end{proof}

We next analyze an envelope descent estimate that accounts for both the gradient estimation error and the inexactness of the inner maximization. For convenience, we introduce
\[
    \Delta_t:=\Phi(x_t)-f(z_t)\ge0,
\]
which represents the dual-gap appearing in the primal descent estimate.


\begin{lemma}\label{lem:descent}
Under \Cref{ass:smoothness,ass:dualPL},
for every $t\ge1$,
\begin{equation*}
    \Phi(x_{t+1})-\Phi(x_t)
    \le -\frac{p_t}{2}\|w_t\|^2
    +\frac{L_\Phi p_t^2}{2}\|w_t\|^2 +p_t\|w_t-\nabla_x f(z_t)\|^2
    +\frac{2L^2p_t}{\mu}\Delta_t.
\end{equation*}
\end{lemma}

\begin{proof}
Note that $2\langle a,b\rangle= \|a\|^2+ \|b\|^2- \|a-b\|^2$ and $\|a+b\|^2\le2\|a\|^2+2\|b\|^2$ give
\begin{align*}
& 2\langle\nabla\Phi(x_t),w_t\rangle
    =  \|\nabla\Phi(x_t)\|^2
        + \|w_t\|^2
        - \|w_t-\nabla\Phi(x_t)\|^2,\\
&  \|w_t-\nabla\Phi(x_t)\|^2
  \le 2\|w_t-\nabla_x f(z_t)\|^2+2\|\nabla_x f(z_t)-\nabla\Phi(x_t)\|^2.
\end{align*}
Using \eqref{eq:envelopedescent} at $x=x_t$ and $x'=x_{t+1}$, together with \eqref{eq:update}, \eqref{eq:envelopeerror}, and the preceding estimate, we deduce that 
\[
    \begin{aligned}
       & \Phi(x_{t+1})-\Phi(x_t)
        \le-p_t\langle\nabla\Phi(x_t),w_t\rangle
        +\frac{L_\Phi p_t^2}{2}\|w_t\|^2\\
        &=-\frac{p_t}{2}\|\nabla\Phi(x_t)\|^2
        -\frac{p_t}{2}\|w_t\|^2
        +\frac{p_t}{2}\|w_t-\nabla\Phi(x_t)\|^2
        +\frac{L_\Phi p_t^2}{2}\|w_t\|^2\\
        &\le-\frac{p_t}{2}\|w_t\|^2
        +\frac{L_\Phi p_t^2}{2}\|w_t\|^2
        +p_t\|w_t-\nabla_x f(z_t)\|^2
        +p_t\|\nabla_x f(z_t)-\nabla\Phi(x_t)\|^2\\
        &\le-\frac{p_t}{2}\|w_t\|^2
        +\frac{L_\Phi p_t^2}{2}\|w_t\|^2
        +p_t\|w_t-\nabla_x f(z_t)\|^2+\frac{2L^2p_t}{\mu}
        [\Phi(x_t)-f(z_t)].
    \end{aligned}
\]
Then the desired result follows directly from the definition of $\Delta_t$.
\end{proof}

The following lemma provides an upper bound on the change in $\Delta_t$ induced by the primal and dual updates.

\begin{lemma}\label{lem:tracking}
Under \Cref{ass:smoothness,ass:dualPL}, let $t_0=\left\lceil\max\{1,(2L)^3\}\right\rceil$. Then, for every $t\ge t_0$,
\begin{equation}
    \Delta_{t+1}-\Delta_t
    \le-\frac{\mu q_t}{2}\Delta_t
    -\frac{q_t}{8}\|v_t\|^2
    +\frac{q_t}{2}\|v_t-\nabla_y f(z_t)\|^2
    +p_t^2\left[
        \frac{L^2}{\mu^2q_t}+2L^2q_t+\frac{L_\Phi+L}{2}
    \right]\|w_t\|^2.
    \label{eq:tracking}
\end{equation}

\end{lemma}

\begin{proof}
For $t\ge t_0$, \Cref{lem:steps} gives
$q_t\le t^{-1/3}\le1/(2L)$.
By the definition of $\Delta_t$, it yields 
\begin{equation}
    \Delta_{t+1}-\Delta_t
    =\Phi(x_{t+1})-\Phi(x_t)
    -[f(x_{t+1},y_{t+1})-f(x_t,y_{t+1})]
    -[f(x_t,y_{t+1})-f(x_t,y_t)].
    \label{eq:gapdecomposition}
\end{equation}

We first bound the dual ascent term. By \Cref{ass:smoothness}, the update \eqref{eq:update}, the identity $2\langle a,b\rangle
=\|a\|^2+\|b\|^2-\|a-b\|^2$, the dual-PL condition \eqref{eq:PL}, and $Lq_t\le1/2$, we derive
    \begin{align}
        &f(x_t,y_{t+1})-f(x_t,y_t)
        \ge\langle\nabla_y f(z_t),y_{t+1}-y_t\rangle
        -\frac L2\|y_{t+1}-y_t\|^2
        =q_t\langle\nabla_y f(z_t),v_t\rangle
        -\frac{Lq_t^2}{2}\|v_t\|^2\nonumber\\
        &=\frac{q_t}{2}\|\nabla_y f(z_t)\|^2
        +\frac{q_t}{2}\|v_t\|^2
        -\frac{q_t}{2}\|v_t-\nabla_y f(z_t)\|^2
        -\frac{Lq_t^2}{2}\|v_t\|^2\nonumber\\
        &\ge\mu q_t\Delta_t
        +\frac{q_t(1-Lq_t)}{2}\|v_t\|^2
        -\frac{q_t}{2}\|v_t-\nabla_y f(z_t)\|^2\nonumber\\
        &\ge\mu q_t\Delta_t
        +\frac{q_t}{4}\|v_t\|^2
        -\frac{q_t}{2}\|v_t-\nabla_y f(z_t)\|^2.\label{eq:dualimprovement}
    \end{align}
    
Next, we bound the primal variation in
\eqref{eq:gapdecomposition}.
Combining \eqref{eq:envelopedescent} and \Cref{ass:smoothness} with \eqref{eq:update}, it leads to
\[
    \begin{aligned}
        \Phi(x_{t+1})-\Phi(x_t)
        &\le-p_t\langle\nabla\Phi(x_t),w_t\rangle
        +\frac{L_\Phi p_t^2}{2}\|w_t\|^2,\\
        f(x_{t+1},y_{t+1})-f(x_t,y_{t+1})
        &\ge-p_t\langle\nabla_x f(x_t,y_{t+1}),w_t\rangle
        -\frac{Lp_t^2}{2}\|w_t\|^2.
    \end{aligned}
\]
Subtracting these inequalities and applying the Cauchy-Schwarz inequality, we obtain
    \begin{align}
        &\Phi(x_{t+1})-\Phi(x_t)
        -f(x_{t+1},y_{t+1})+f(x_t,y_{t+1})\nonumber\\
        &\le p_t\langle\nabla_x f(x_t,y_{t+1})
        -\nabla\Phi(x_t),w_t\rangle
        +\frac{L_\Phi+L}{2}p_t^2\|w_t\|^2\nonumber\\
        &=p_t\langle\nabla_x f(x_t,y_{t+1})
        -\nabla_x f(z_t),w_t\rangle+p_t\langle\nabla_x f(z_t)
        -\nabla\Phi(x_t),w_t\rangle
        +\frac{L_\Phi+L}{2}p_t^2\|w_t\|^2\nonumber\\
        &\le p_t\|\nabla_x f(x_t,y_{t+1})
        -\nabla_x f(z_t)\|\|w_t\|+p_t\|\nabla_x f(z_t)
        -\nabla\Phi(x_t)\|\|w_t\|
        +\frac{L_\Phi+L}{2}p_t^2\|w_t\|^2\nonumber\\
        &\le Lp_tq_t\|w_t\|\|v_t\|
        +p_t\sqrt{\frac{2L^2}{\mu}\Delta_t}\|w_t\|
        +\frac{L_\Phi+L}{2}p_t^2\|w_t\|^2,\label{eq:primal-bound}
    \end{align}
where the last inequality follows from
$\|\nabla_x f(x_t,y_{t+1})-\nabla_x f(z_t)\|
\le Lq_t\|v_t\|$
and \eqref{eq:envelopeerror}. It follows from Young's inequality $ab\le\eta a^2+b^2/(4\eta)$, with the respective choices $(a,b,\eta)=(\sqrt{\Delta_t},p_t\sqrt{2L^2/\mu}\|w_t\|,\mu q_t/2)$ and $(a,b,\eta)=(\|v_t\|,Lp_tq_t\|w_t\|,q_t/8)$, that
\[
    \begin{aligned}
        p_t\sqrt{\frac{2L^2}{\mu}\Delta_t}\|w_t\|
        &\le\frac{\mu q_t}{2}\Delta_t
        +\frac{L^2p_t^2}{\mu^2q_t}\|w_t\|^2,\\
        Lp_tq_t\|w_t\|\|v_t\|
        &\le\frac{q_t}{8}\|v_t\|^2
        +2L^2p_t^2q_t\|w_t\|^2.
    \end{aligned}
\]
This, together with \eqref{eq:primal-bound}, leads to
\begin{equation*}
        \Phi(x_{t+1})-\Phi(x_t)
        -f(x_{t+1},y_{t+1})+f(x_t,y_{t+1})
        \le\frac{\mu q_t}{2}\Delta_t
        +\frac{q_t}{8}\|v_t\|^2+p_t^2\left[
        \frac{L^2}{\mu^2q_t}
        +2L^2q_t+\frac{L_\Phi+L}{2}
        \right]\|w_t\|^2.
\end{equation*}

Finally, substituting the above inequality and \eqref{eq:dualimprovement} into \eqref{eq:gapdecomposition} gives
\[
    \Delta_{t+1}-\Delta_t
    \le\left(\frac{\mu q_t}{2}-\mu q_t\right)\Delta_t
    +\left(\frac{q_t}{8}-\frac{q_t}{4}\right)\|v_t\|^2
    +\frac{q_t}{2}\|v_t-\nabla_y f(z_t)\|^2
    +p_t^2\left(
        \frac{L^2}{\mu^2q_t}
        +2L^2q_t+\frac{L_\Phi+L}{2}
    \right)\|w_t\|^2,
\]
which completes the proof.
\end{proof}

\subsection{Lyapunov analysis}\label{sec:Lyapunov}

In this subsection, we develop a Lyapunov analysis to derive logarithmic bounds on the expected cumulative weighted contributions of the update directions and associated errors. The Lyapunov function is constructed following the approach of \citet{Huang2025AdaMSGDA}; however, our analysis differs substantially in how the resulting recursion is controlled. Unlike the analysis in \cite{Huang2025AdaMSGDA}, which requires additional problem-dependent restrictions on the algorithmic parameters, we exploit the stepsize properties in \Cref{lem:steps} and the cumulative bounds established in \Cref{prop:threshold} to control the positive terms in the Lyapunov recursion. Specifically, we conduct a case-by-case analysis based on whether $M_t$ and $S_t^y$ exceed the threshold $t^{1/3}$, taking advantage of the corresponding stepsize behaviors and cumulative bounds. Consequently, AdaVRSGDA requires no additional problem-dependent restrictions on its algorithmic parameters beyond their prescribed ranges. We first introduce the Lyapunov function as follows.

\begin{definition}\label{def:lyapunov}
For $t\ge1$, define the Lyapunov function
\[
    V_t:=\Phi(x_t)-\Phi_*+\lambda\Delta_t
    +\gamma\frac{q_t}{\beta_t}\|e_t\|^2,
\]
where $\lambda=8L^2/\mu^2$ and $\gamma=3(2+\lambda/2)$ are fixed positive constants.
\end{definition}

The constants $\lambda$ and $\gamma$ are chosen to control the contributions of the dual optimality gap and the gradient estimation error, respectively, in the Lyapunov descent estimate. The following lemma establishes the resulting cumulative bound.

\begin{lemma}\label{lem:weightedbound}
Suppose that \Crefrange{ass:smoothness}{ass:stochastic} hold and that the iterates $\{z_t\}$ are generated by \Cref{alg:C1} from a fixed initial point $z_1$, with $0<a_y<a_x\le1/2$. Then, for every $T\ge1$,
\begin{equation}
    \mathbb E\left[\sum_{t=1}^T
    \left(p_t\|w_t\|^2+q_t\|v_t\|^2+q_t\|e_t\|^2+q_t\Delta_t\right)\right]
    \le C_0(1+\log T),
    \label{eq:budget}
\end{equation}
where $C_0>0$ is a constant independent of $T$, given by
\[
    \begin{aligned}
        C_0:={}&\mathbb E\left[\sum_{t=1}^{t_0-1}
        \left(p_t\|w_t\|^2+q_t\|v_t\|^2
        +q_t\|e_t\|^2+q_t\Delta_t\right)\right]\\
        &+\max\{4,16/\lambda,1,\mu/(2L^2)\}
        \left[\mathbb E[V_{t_0}]
        +AH_x(1+\log H_x)+AH_y(1+\log H_y)
        +4\gamma\sigma^2\right].
    \end{aligned}
\]
Here, $t_0$ is specified in \Cref{lem:tracking}, $A:=C_x+D_x+C_y$, and
\[
    C_x:=\frac{L_\Phi+\lambda(L_\Phi+L)}{2}
    +2\lambda L^2+4\gamma L^2,
    \qquad D_x:=\frac{\lambda L^2}{\mu^2},
    \qquad C_y:=4\gamma L^2.
\]
The constants $H_x$ and $H_y$ are defined by
\[
    \begin{aligned}
        H_x&:=\max\{1,(8C_x)^{1/a_x},(8D_x)^{1/(a_x-a_y)}\},\\
        H_y&:=\max\{1,(16C_y/\lambda)^{1/(2a_y)}\}.
    \end{aligned}
\]
\end{lemma}

\begin{proof}
We first show that $C_0$ is finite. It follows from \Cref{alg:C1} that $d_1=(w_1,v_1)=G(z_1;\xi_1)$. Recalling that $e_t:=d_t-\nabla f(z_t)$, we have $e_1=d_1-\nabla f(z_1)=G(z_1;\xi_1)-\nabla f(z_1)$. This, along with \Cref{ass:stochastic}, gives $\mathbb E[\|e_1\|^2]\le\sigma^2$. Since $z_1$ is fixed, both $\mathbb E[\|z_1\|^2]$ and $\mathbb E[\|e_1\|^2]$ are finite. Suppose that $\mathbb E[\|z_t\|^2]<\infty$ and $\mathbb E[\|e_t\|^2]<\infty$. By the definition of $e_t$, the inequality $\|a+b\|^2\le2\|a\|^2+2\|b\|^2$, and \Cref{ass:smoothness}, we obtain
\[
    \begin{aligned}
        \|d_t\|^2
        &=\|\nabla f(z_t)+e_t\|^2
        \le 2\|\nabla f(z_t)\|^2+2\|e_t\|^2
        \le 4\|\nabla f(z_t)-\nabla f(0)\|^2
        +4\|\nabla f(0)\|^2+2\|e_t\|^2\\
        &\le 4L^2\|z_t\|^2+4\|\nabla f(0)\|^2+2\|e_t\|^2.
    \end{aligned}
\]
Hence, $\mathbb E[\|d_t\|^2]<\infty$. Using \eqref{eq:update}, $d_t=(w_t,v_t)$, and $0<p_t\le q_t\le1$ in \Cref{lem:steps}, it yields 
\[
    \|z_{t+1}\|^2
    \le 2\|z_t\|^2+2\|z_{t+1}-z_t\|^2
    \le 2\|z_t\|^2+2\|d_t\|^2.
\]
By \Cref{lem:estimator} and $0<\beta_t\le 1$, we further get
\[
    \mathbb E_t[\|e_{t+1}\|^2]
    \le (1-\beta_t)\|e_t\|^2+2L^2\|d_t\|^2+2\sigma^2.
\]
Taking expectations in the above two inequalities and applying induction, we conclude that $\mathbb E[\|z_t\|^2]<\infty$, $\mathbb E[\|d_t\|^2]<\infty$, and $\mathbb E[\|e_t\|^2]<\infty$ for every finite $t$. Combined with $\|x_t\|\le\|z_t\|$ and the bounds
\[
\begin{aligned}
&|f(z_t)|\le |f(0)|+\|\nabla f(0)\|\|z_t\|+\frac{L}{2}\|z_t\|^2
\qquad{\rm and}\qquad
|\Phi(x_t)|\le |\Phi(0)|+\|\nabla\Phi(0)\|\|x_t\|+\frac{L_\Phi}{2}\|x_t\|^2,
\end{aligned}
\]
which follow from \Cref{ass:smoothness,lem:geometry}, we have $\mathbb E[\,|f(z_t)|\,]<\infty$ and $\mathbb E[\,|\Phi(x_t)|\,]<\infty$. Consequently, $\mathbb E[\,\Delta_t\,]=\mathbb E[\,\Phi(x_t)\,]-\mathbb E[\,f(z_t)\,]<\infty$, where $\Delta_t\ge0$ was used.
Furthermore, since $0<p_t\le q_t\le 1$ and $q_t/\beta_t\le t^{1/3}$ by \Cref{lem:steps}, the definition of $V_t$ in \Cref{def:lyapunov} implies that $\mathbb E[V_t]<\infty$. Therefore, $C_0$ is finite and independent of $T$.

For $1\le T<t_0$, the nonnegativity of the summands and the definition of $C_0$ imply that
\[
    \begin{aligned}
        \mathbb E\left[\sum_{t=1}^T
        \left(p_t\|w_t\|^2+q_t\|v_t\|^2
        +q_t\|e_t\|^2+q_t\Delta_t\right)\right]
        &\,\le\,\mathbb E\left[\sum_{t=1}^{t_0-1}
        \left(p_t\|w_t\|^2+q_t\|v_t\|^2
        +q_t\|e_t\|^2+q_t\Delta_t\right)\right]\\
        &\,\le\, C_0\le C_0(1+\log T).
    \end{aligned}
\]
Thus, \eqref{eq:budget} holds for $1\le T<t_0$. It remains to consider the case $T\ge t_0$. By \Cref{def:lyapunov},
\[
    \begin{aligned}
        \mathbb E_t[V_{t+1}]-V_t
        = \Phi(x_{t+1})-\Phi(x_t)+\lambda(\Delta_{t+1}-\Delta_t)
        +\gamma\left(\mathbb E_t\left[\frac{q_{t+1}}{\beta_{t+1}}\|e_{t+1}\|^2\right]
        -\frac{q_t}{\beta_t}\|e_t\|^2\right).
    \end{aligned}
\]
Combining this with \Cref{lem:descent}, \Cref{lem:tracking}, and \Cref{cor:weightederror}, and noting that $\|e_t\|^2=\|d_t-\nabla f(z_t)\|^2=\|w_t-\nabla_x f(z_t)\|^2+\|v_t-\nabla_y f(z_t)\|^2$, we obtain
\begin{equation}
    \begin{aligned}
        \mathbb E_t[V_{t+1}]-V_t
        \le{}&-\frac{p_t}{2}\|w_t\|^2
        -\frac{\lambda q_t}{8}\|v_t\|^2 \\
        &+\left(p_t-\frac{\gamma q_t}{3}\right)
        \|w_t-\nabla_x f(z_t)\|^2
        +\left(\frac{\lambda q_t}{2}-\frac{\gamma q_t}{3}\right)
        \|v_t-\nabla_y f(z_t)\|^2 \\
        &+\left(\frac{2L^2p_t}{\mu}
        -\frac{\lambda\mu q_t}{2}\right)\Delta_t \\
        &+\left[\frac{L_\Phi+\lambda(L_\Phi+L)}{2}
        +2\lambda L^2q_t
        +4\gamma L^2\frac{q_t}{\beta_t}\right]
        p_t^2\|w_t\|^2 \\
        &+\frac{\lambda L^2p_t^2}{\mu^2q_t}\|w_t\|^2
        +4\gamma L^2\frac{q_t^3}{\beta_t}\|v_t\|^2
        +4\gamma q_t\beta_t\sigma^2.
    \end{aligned}
    \label{eq:wei-bound-1}
\end{equation}
Since $\lambda$ and $\gamma$ are positive by \Cref{def:lyapunov}, we have $\gamma/3=2+\lambda/2$ and $\lambda\mu/2=4L^2/\mu$. This, together with $p_t\le q_t$ from \Cref{lem:steps}, leads to
    \begin{align}
        p_t-\frac{\gamma q_t}{3}
        &\le-\left(1+\frac{\lambda}{2}\right)q_t
        \le-q_t,\nonumber\\
        \frac{\lambda q_t}{2}-\frac{\gamma q_t}{3}
        &=-2q_t\le-q_t,\nonumber\\
        \frac{2L^2p_t}{\mu}-\frac{\lambda\mu q_t}{2}
        &=\frac{2L^2p_t}{\mu}
        -\frac{4L^2q_t}{\mu}
        \le-\frac{2L^2q_t}{\mu}.\label{eq:wei-bound-2}
    \end{align}
Then, recalling the above identity for $\|e_t\|^2$, it yields
\begin{equation}\label{eq:wei-bound-3}
  \left(p_t-\frac{\gamma q_t}{3}\right)
        \|w_t-\nabla_x f(z_t)\|^2+\left(\frac{\lambda q_t}{2}-\frac{\gamma q_t}{3}\right)
        \|v_t-\nabla_y f(z_t)\|^2
    \le  -q_t\|e_t\|^2.  
\end{equation}
By \Cref{lem:steps}, $q_t\le t^{-1/3}$. Combined with $\beta_t=t^{-2/3}$, it gives $\max\{1,q_t,q_t/\beta_t\}\le t^{1/3}$. Substituting this bound, \eqref{eq:wei-bound-2}, and \eqref{eq:wei-bound-3} into \eqref{eq:wei-bound-1}, and using the definitions of $C_x$, $C_y$, and $D_x$, we arrive at
\begin{equation}
    \begin{aligned}
        \mathbb E_t[V_{t+1}]-V_t
        \le{}&-\frac{p_t}{2}\|w_t\|^2
        -\frac{\lambda q_t}{8}\|v_t\|^2
        -q_t\|e_t\|^2
        -\frac{2L^2q_t}{\mu}\Delta_t+C_xt^{1/3}p_t^2\|w_t\|^2\\
        {}& +D_x\frac{p_t^2}{q_t}\|w_t\|^2
        +C_y\frac{q_t^3}{\beta_t}\|v_t\|^2
        +4\gamma q_t\beta_t\sigma^2.
    \end{aligned}
    \label{eq:directioncoefficients}
\end{equation}

In the following, we derive upper bounds on $\mathcal A_t$ and $\mathcal B_t$, the respective sums of the coefficients of $p_t\|w_t\|^2$ and $q_t\|v_t\|^2$ in \eqref{eq:directioncoefficients}. Collecting the terms involving $p_t\|w_t\|^2$ and $q_t\|v_t\|^2$ separately gives
\[
    \mathcal A_t:=-\frac12+C_xt^{1/3}p_t+D_x\frac{p_t}{q_t},
    \qquad \mathcal B_t:=-\frac\lambda8+C_y\frac{q_t^2}{\beta_t}.
\]
By the definitions of $H_x$ and $H_y$, we have
\[
    C_xH_x^{-a_x}\le\frac18,\qquad
    D_xH_x^{-(a_x-a_y)}\le\frac18,\qquad
    C_yH_y^{-2a_y}\le\frac\lambda{16}.
\]
If $M_t\ge H_xt^{1/3}$, then, since $0<a_y<a_x$, the update of $p_t$ in \eqref{eq:primalstep}, together with \Cref{lem:steps}, yields
\[
    t^{1/3}p_t=(M_t/t^{1/3})^{-a_x}\le H_x^{-a_x},
    \qquad
    \frac{p_t}{q_t}\le H_x^{-(a_x-a_y)}.
\]
Therefore, we get $\mathcal A_t\le-\frac12+C_xH_x^{-a_x}+D_xH_x^{-(a_x-a_y)}\le-\frac14$. In the other case, where $M_t<H_xt^{1/3}$, the bounds $t^{1/3}p_t\le1$ and $p_t/q_t\le1$ from \Cref{lem:steps} imply that $\mathcal A_t\le-1/2+C_x+D_x\le-1/4+C_x+D_x$. Combining the two cases and using $A\ge C_x+D_x$, we conclude that
$$
\mathcal A_t\le-\frac14+A\mathbf1_{\{M_t<H_xt^{1/3}\}}.
$$
Similarly, if $S_t^y\ge H_yt^{1/3}$, then, by \eqref{eq:dualstep} and $\beta_t=t^{-2/3}$, we have $q_t^2/\beta_t=(S_t^y/t^{1/3})^{-2a_y}\le H_y^{-2a_y}$, and hence $\mathcal B_t\le-\lambda/16$. In the other case, where $S_t^y<H_yt^{1/3}$, the bound $q_t^2/\beta_t\le1$ yields $\mathcal B_t\le-\lambda/8+C_y\le-\lambda/16+C_y$. It follows from these two cases and $A\ge C_y$ that
$$
\mathcal B_t\le-\frac\lambda{16}+A\mathbf1_{\{S_t^y<H_yt^{1/3}\}}.
$$
Substituting the bounds on $\mathcal A_t$ and $\mathcal B_t$ into \eqref{eq:directioncoefficients} yields
\[
    \begin{aligned}
        \mathbb E_t[V_{t+1}]-V_t
        \le{}&-\frac14p_t\|w_t\|^2
        -\frac{\lambda}{16}q_t\|v_t\|^2
        -q_t\|e_t\|^2
        -\frac{2L^2}{\mu}q_t\Delta_t\\
        &+Ap_t\|w_t\|^2\mathbf1_{\{M_t<H_xt^{1/3}\}}
        +Aq_t\|v_t\|^2\mathbf1_{\{S_t^y<H_yt^{1/3}\}}
        +4\gamma q_t\beta_t\sigma^2\\
        =&-W_t+P_t,
    \end{aligned}
\]
where 
\[
    \begin{aligned}
        W_t&:=\frac14p_t\|w_t\|^2+\frac{\lambda}{16}q_t\|v_t\|^2
        +q_t\|e_t\|^2+\frac{2L^2}{\mu}q_t\Delta_t,\\
        P_t&:=Ap_t\|w_t\|^2\mathbf1_{\{M_t<H_xt^{1/3}\}}
        +Aq_t\|v_t\|^2\mathbf1_{\{S_t^y<H_yt^{1/3}\}}
        +4\gamma q_t\beta_t\sigma^2.
    \end{aligned}
\]
Then, taking expectations and summing over $t=t_0,\ldots,T$ for any $T\ge t_0$, we obtain 
\[
    \mathbb E\left[\sum_{t=t_0}^T W_t\right]
    \le\mathbb E[V_{t_0}]-\mathbb E[V_{T+1}]
    +\mathbb E\left[\sum_{t=t_0}^T P_t\right].
\]
Since $V_{T+1}\ge0$ and $P_t\ge0$, substituting the definitions of $W_t$ and $P_t$ into the above inequality and applying \Cref{prop:threshold} yields
\begin{equation}
    \begin{aligned}
        &\mathbb E\left[\sum_{t=t_0}^T
        \left(\frac14p_t\|w_t\|^2+\frac{\lambda}{16}q_t\|v_t\|^2
        +q_t\|e_t\|^2+\frac{2L^2}{\mu}q_t\Delta_t\right)\right]\\
        &\le\mathbb E[V_{t_0}]
        +AH_x\log(H_xT^{1/3})+AH_y\log(H_yT^{1/3})
        +4\gamma\sigma^2(1+\log T).
    \end{aligned}
    \label{eq:budgettelescoping}
\end{equation}
Let $m:=\max\{4,16/\lambda,1,\mu/(2L^2)\}$. By the choice of $m$, we have
\[
    p_t\|w_t\|^2+q_t\|v_t\|^2
    +q_t\|e_t\|^2+q_t\Delta_t\le mW_t.
\]
Moreover, it follows from $H_x,H_y\ge1$ and $T\ge1$ that $\log(H_xT^{1/3})=\log H_x+\frac13\log T\le(1+\log H_x)(1+\log T)$, with an analogous bound for $H_y$. Combining these estimates with \eqref{eq:budgettelescoping} and adding the finite initial segment establishes \eqref{eq:budget} for $T\ge t_0$.


Overall, the desired result follows.

\end{proof}

\Cref{lem:weightedbound} further establishes bounds on the average gradient estimator norm and the sum of the inverse dual stepsizes, as follows.

\begin{corollary}
    \label{cor:directionbounds}
Under the conditions of \Cref{lem:weightedbound}, for every $T\ge1$,
\[
    \frac1T\sum_{t=1}^T\mathbb E[\,\|d_t\|\,]
    \le C_1T^{-1/3}(1+\log T)^{1/[2(1-a_x)]},
\]
and
\begin{equation}
    \mathbb E\left[\sum_{t=1}^Tq_t^{-1}\right]
    \le C_2T^{4/3}(1+\log T)^{a_y/(1-a_x)},
    \label{eq:inversesteps}
\end{equation}
where $C_1=\left(2^{1-a_x}+2C_0\right)^{1/[2(1-a_x)]}$ and $C_2=1+\left(2^{1-a_x}+2C_0\right)^{a_y/(1-a_x)}$ are positive constants.
\end{corollary}

\begin{proof}
Define $R_T:=S_T^x+S_T^y-1=1+\sum_{t=1}^T\|d_t\|^2$, where $d_t=(w_t,v_t)$ and $S_T^x,S_T^y$ are defined in \eqref{eq:energy}. Since $S_T^x,S_T^y\ge1$, we have $M_T=\max\{S_T^x,S_T^y\}\le S_T^x+S_T^y-1=R_T$. This, together with the fact that $q_t\ge p_t\ge p_T$ for all $1\le t\le T$ and \eqref{eq:primalstep}, leads to
\[
    \begin{aligned}
        \sum_{t=1}^T\bigl(p_t\|w_t\|^2+q_t\|v_t\|^2\bigr)
        &\ge p_T(R_T-1)
        \ge T^{-1/3}\min\{1,(R_T/T^{1/3})^{-a_x}\}(R_T-1).
    \end{aligned}
\]
If $R_T\ge2T^{1/3}\ge2$, then $R_T-1\ge R_T/2$ and $\min\{1,(R_T/T^{1/3})^{-a_x}\}=(R_T/T^{1/3})^{-a_x}$. Consequently,
\[
    \begin{aligned}
        \sum_{t=1}^T\bigl(p_t\|w_t\|^2+q_t\|v_t\|^2\bigr)
        &\ge\frac12T^{-1/3}(R_T/T^{1/3})^{-a_x}R_T
        =\frac12T^{-(1-a_x)/3}R_T^{1-a_x},
    \end{aligned}
\]
which implies that $R_T^{1-a_x}\le2T^{(1-a_x)/3}\sum_{t=1}^T\bigl(p_t\|w_t\|^2+q_t\|v_t\|^2\bigr)$. Otherwise, if $R_T<2T^{1/3}$, then $R_T^{1-a_x}\le2^{1-a_x}T^{(1-a_x)/3}$. Combining the two cases, we obtain
\[
    R_T^{1-a_x}\le2^{1-a_x}T^{(1-a_x)/3}
    +2T^{(1-a_x)/3}
    \sum_{t=1}^T\bigl(p_t\|w_t\|^2+q_t\|v_t\|^2\bigr).
\]
Taking expectations in the above inequality and applying \Cref{lem:weightedbound} yields
\begin{equation}
    \mathbb E[R_T^{1-a_x}]
    \le\bigl(2^{1-a_x}+2C_0\bigr)
    T^{(1-a_x)/3}(1+\log T).
    \label{eq:fractionalmoment}
\end{equation}
It follows from the Cauchy-Schwarz inequality that
\[
    \sum_{t=1}^T\|d_t\|
    \le\sqrt{T\sum_{t=1}^T\|d_t\|^2}
    =\sqrt{T(R_T-1)}
    \le\sqrt{TR_T}.
\]
Since $a_x\le1/2$, the function $u\mapsto u^{1/[2(1-a_x)]}$ is concave on $[0,\infty)$. This, along with Jensen's inequality and \eqref{eq:fractionalmoment}, leads to
\[
    \begin{aligned}
        &\frac1T\sum_{t=1}^T\mathbb E[\,\|d_t\|\,]
        \le T^{-1/2}\mathbb E[\,\sqrt{R_T}\,]
        =T^{-1/2}\mathbb E\left[(R_T^{1-a_x})^{1/[2(1-a_x)]}\right]
        \le T^{-1/2}\big(\mathbb E[\,R_T^{1-a_x}]\big)^{1/[2(1-a_x)\,]}\\
        &\le (2^{1-a_x}+2C_0)^{1/[2(1-a_x)]}
        T^{-1/3}(1+\log T)^{1/[2(1-a_x)]}
        =C_1T^{-1/3}(1+\log T)^{1/[2(1-a_x)]},
    \end{aligned}
\]
which gives the first result.

For the inverse dual stepsizes, the monotonicity of $q_t$ from \Cref{lem:steps}, the definition of $q_T$, and $S_T^y\le R_T$ imply that
\[
    \begin{aligned}
        \sum_{t=1}^Tq_t^{-1}
        &\le\frac{T}{q_T}
        =T^{4/3}\max\{1,(S_T^y/T^{1/3})^{a_y}\}
        \le T^{4/3}\bigl(1+T^{-a_y/3}R_T^{a_y}\bigr).
    \end{aligned}
\]
Since $0<a_y<a_x\le1/2$, we have $0<a_y/(1-a_x)<1$. Then, using Jensen's inequality, \eqref{eq:fractionalmoment}, and $(1+\log T)^{a_y/(1-a_x)}\ge1$ for $T\ge1$, we get
\[
    \begin{aligned}
        &\mathbb E\left[\sum_{t=1}^Tq_t^{-1}\right]
        \le T^{4/3}\left[1+T^{-a_y/3}
        (\mathbb E[R_T^{1-a_x}])^{a_y/(1-a_x)}\right]\\
        &\le T^{4/3}\left[1+
        (2^{1-a_x}+2C_0)^{a_y/(1-a_x)}
        (1+\log T)^{a_y/(1-a_x)}\right]\\
        &\le \left[1+(2^{1-a_x}+2C_0)^{a_y/(1-a_x)}\right]
        T^{4/3}(1+\log T)^{a_y/(1-a_x)}\\
        &=C_2T^{4/3}(1+\log T)^{a_y/(1-a_x)}.
    \end{aligned}
\]
This completes the proof.
\end{proof}

\subsection{Stationarity guarantees}

We now present the main stationarity guarantee for AdaVRSGDA.


\begin{theorem}\label{thm:main}
Suppose that \Crefrange{ass:smoothness}{ass:stochastic} hold and that the iterates $\{z_t\}$ are generated by \Cref{alg:C1} from a fixed initial point $z_1$, with $0<a_y<a_x\le1/2$. For every $T\ge1$, let $\tau$ be independent of all algorithmic samples and uniform on $\{1,\ldots,T\}$. Then
\[
    \max\Big\{\mathbb E[\,\|\nabla\Phi(x_\tau)\|\,],\mathbb E[\,\|\nabla f(z_\tau)\|\,]\Big\}
    \le C_3T^{-1/3}(1+\log T)^{1/[2(1-a_x)]},
\]
where
\[
    C_3:=C_1+\max\left\{1,\sqrt{\frac{2L^2}{\mu}}\right\}\sqrt{2C_0C_2}\,,
\]
with $C_0$ defined in \Cref{lem:weightedbound} and $C_1,C_2$ defined in \Cref{cor:directionbounds}.
\end{theorem}

\begin{proof}
By the Cauchy-Schwarz inequality and $(a+b)^2\le2(a^2+b^2)$, we have
\[
    \begin{aligned}
        \sum_{t=1}^T\big(\|e_t\|+\sqrt{\Delta_t}\,\big)
        &\le\sqrt2
        \left[\sum_{t=1}^Tq_t\big(\|e_t\|^2+\Delta_t\big)\right]^{1/2}
        \left[\sum_{t=1}^Tq_t^{-1}\right]^{1/2}.
    \end{aligned}
\]
Taking expectations and applying the Cauchy-Schwarz inequality again, together with \Cref{lem:weightedbound} and \eqref{eq:inversesteps}, yields
    \begin{align}
        \frac1T\sum_{t=1}^T\mathbb E[\,\|e_t\|+\sqrt{\Delta_t}\,]
        &\le\frac{\sqrt2}{T}
        \left(\mathbb E\left[\sum_{t=1}^Tq_t(\|e_t\|^2+\Delta_t)\right]\right)^{1/2}
        \left(\mathbb E\left[\sum_{t=1}^Tq_t^{-1}\right]\right)^{1/2}\nonumber\\[4pt]
        &\le\sqrt{2C_0C_2}\,T^{-1/3}
        (1+\log T)^{(1-a_x+a_y)/[2(1-a_x)]}.\label{eq:unweightederror}
    \end{align}

Note that $\|\nabla\Phi(x_t)\|\le\|\nabla_x f(z_t)\|+\|\nabla_x f(z_t)-\nabla\Phi(x_t)\|\le\|\nabla f(z_t)\|+\|\nabla_x f(z_t)-\nabla\Phi(x_t)\|$ and $\nabla f(z_t)=d_t-e_t$. It follows from \eqref{eq:envelopeerror} that
\begin{equation*}
    \begin{aligned}
        \max\Big\{\|\nabla f(z_t)\|,\,\|\nabla\Phi(x_t)\|\Big\}
        &\le\|\nabla f(z_t)\|+\|\nabla_x f(z_t)-\nabla\Phi(x_t)\|
        \le\|d_t\|+\|e_t\|
        +\sqrt{\frac{2L^2}{\mu}}\sqrt{\Delta_t}\\
        &\le\|d_t\|
        +\max\left\{1,\sqrt{\frac{2L^2}{\mu}}\right\}
        \big(\|e_t\|+\sqrt{\Delta_t}\,\big).
    \end{aligned}
\end{equation*}
This, along with \Cref{cor:directionbounds}
and \eqref{eq:unweightederror}, leads to
    \begin{align}
        &\max\left\{
            \frac1T\sum_{t=1}^T\mathbb E[\,\|\nabla f(z_t)\|\,],\,
            \frac1T\sum_{t=1}^T\mathbb E[\,\|\nabla\Phi(x_t)\|\,]\right\}\nonumber\\
        &\le C_1T^{-1/3}(1+\log T)^{1/[2(1-a_x)]}
        +\max\left\{1,\sqrt{\frac{2L^2}{\mu}}\right\}
        \sqrt{2C_0C_2}\,T^{-1/3}
        (1+\log T)^{(1-a_x+a_y)/[2(1-a_x)]}\nonumber\\
        &\le C_3T^{-1/3}(1+\log T)^{1/[2(1-a_x)]},\label{eq:averagestationarity}
    \end{align}
where the last inequality follows from $a_y<a_x$, $1+\log T\ge1$, and the definition of $C_3$. Since $\tau$ is uniformly distributed over $\{1,\ldots,T\}$ and independent of the algorithmic samples, it gives
\[
    \mathbb E[\,\|\nabla f(z_\tau)\|\,]
    =\frac1T\sum_{t=1}^T\mathbb E[\,\|\nabla f(z_t)\|\,],
    \qquad
    \mathbb E[\,\|\nabla\Phi(x_\tau)\|\,]
    =\frac1T\sum_{t=1}^T\mathbb E[\,\|\nabla\Phi(x_t)\|\,].
\]
Then the desired result follows from \eqref{eq:averagestationarity}.
\end{proof}

\begin{remark}
For any fixed parameters satisfying $0<a_y<a_x\le1/2$ and any $0<\varepsilon\le e^{-1}$, \Cref{thm:main} ensures that both expected gradient norms are at most $\varepsilon$ by choosing
\[
    T=\left\lceil
    K\varepsilon^{-3}(1+\log(1/\varepsilon))^{3/[2(1-a_x)]}
    \right\rceil,
\]
where $K>0$ is a sufficiently large constant independent of $\varepsilon$. Since AdaVRSGDA requires one joint stochastic gradient evaluation for initialization and two per iteration, its stochastic first-order oracle (SFO) complexity is
\[
    N_{\mathrm{SFO}}(\varepsilon)
    =O\left(\varepsilon^{-3}
    (1+\log(1/\varepsilon))^{3/[2(1-a_x)]}\right)
    =\widetilde O(\varepsilon^{-3}).
\]
In particular, for the parameter choice $(a_x,a_y)=(1/5,1/10)$ used in our experiments, the SFO complexity reduces to
\[
    N_{\mathrm{SFO}}(\varepsilon)
    =O\left(\varepsilon^{-3}
    (1+\log(1/\varepsilon))^{15/8}\right).
\]
\end{remark}

\section{Numerical experiments}\label{sec:experiments}

In this section, we evaluate the numerical performance of AdaVRSGDA on two synthetic minimax problems and robust regression problems on real-world datasets. All test problems satisfy the dual-PL condition, with stochastic gradient oracles satisfying the unbiasedness, bounded variance, and mean-square smoothness assumptions. For comparison, four existing stochastic minimax algorithms are considered: TiAda \citep{Li2022TiAda}, Stoc-AGDA and Smoothed-AGDA \citep{Yang2022SingleLoop}, and AdaMSGDA with diagonal RMS scaling \citep{Huang2025AdaMSGDA}. All algorithms are implemented in Python 3.9.6, and the experiments are conducted on a computer equipped with an Apple M4 processor and 16 GB of RAM.

Throughout the experiments, the parameters of AdaVRSGDA are fixed as $(a_x,a_y)=(1/5,1/10)$ and $S_0^x=S_0^y=1$. The competing algorithms also use fixed parameter values in the two synthetic experiments, with their choices based on the corresponding literature and preliminary experiments. Specifically, we set $\eta_x=1/3$, $\eta_y=0.01$, $\alpha=0.6$, $\beta=0.4$, and $v_0^x=v_0^y=1$ for TiAda; $\tau_1=0.1$ and $\tau_2=0.5$ for Stoc-AGDA; $\tau_1=0.1$, $\tau_2=0.5$, $p=10$, and $\beta=0.9$ for Smoothed-AGDA; and $k=5$, $m=125$, $\gamma=0.1$, $\lambda=0.5$, $\tau=0.01$, $\rho=0.3$, and $c_1=c_2=0.2$ for AdaMSGDA. In the robust regression experiment, a common curvature-based parameter selection rule is employed across all competing algorithms to account for the varying curvature scales of different datasets, as described in \Cref{subsec:regression}.

To ensure a fair comparison, all algorithms are given the same budget of stochastic gradient queries in each experimental setting. Consistent with our theoretical analysis, we use two trajectory-averaged stationarity measures:
\[
    J_T=\frac{1}{T}\sum_{t=1}^{T}\|\nabla f(z_t)\|,\qquad
    E_T=\frac{1}{T}\sum_{t=1}^{T}\|\nabla\Phi(x_t)\|,
\]
where $z_t=(x_t,y_t)$ denotes the primal-dual iterate before the $t$-th update, and $T$ is the number of updates completed within the prescribed query budget. Here, $J_t$ and $E_t$ describe the convergence behavior up to iteration $t$, while $J_T$ and $E_T$ denote their final values under the prescribed query budget.  Each experimental setting is repeated 40 times using random seeds from 1 to 40, with paired seeds across all algorithms. The convergence curves are averaged over these runs, and the numerical results are reported as means and sample standard deviations in the tables.

\subsection{McCormick game}\label{subsec:mccormick}

We first examine the performance of AdaVRSGDA under different noise conditions using the McCormick game studied in \cite{Yang2022SingleLoop,Li2022TiAda}. Consider the minimax problem $\min\limits_{x\in\mathbb{R}^2}\max\limits_{y\in\mathbb{R}^2}f(x,y)$, where
\[
    f(x,y)=\sin(x_1+x_2)+(x_1-x_2)^2-1.5x_1+2.5x_2+1+x^\top y-\frac{1}{2}\|y\|^2.
\]
The objective function is nonconvex in $x$ and $1$-strongly concave in $y$, with the unique maximizer $y^*(x)=x$.

The sample objective function is defined as $F(z;\xi)=f(z)+\sigma\xi^\top z$, where the components of $\xi\in\mathbb{R}^4$ are independent and identically distributed with zero mean and unit variance. Consequently, $\mathbb{E}_{\xi}[F(z;\xi)]=f(z)$, and the stochastic gradient oracle is given by $G(z;\xi)=\nabla_z F(z;\xi)=\nabla f(z)+\sigma\xi$. We consider three noise distributions: the standard Gaussian distribution, Student's $t$ distribution with three degrees of freedom, and a Gaussian mixture of $\mathcal{N}(0,0.1^2)$ and $\mathcal{N}(0,10^2)$ with probabilities $0.99$ and $0.01$, respectively. Each distribution is standardized to have unit variance before being scaled by $\sigma\in\{0.1,0.5,1\}$. The initial point $z_1$ is drawn from $\mathcal{N}(0,I_4)$ and shared by all algorithms within each run. The minibatch size is one, and the stochastic gradient query budget is $2\times10^5$.

\begin{figure}[htbp]
    \centering
    \includegraphics[width=\textwidth]{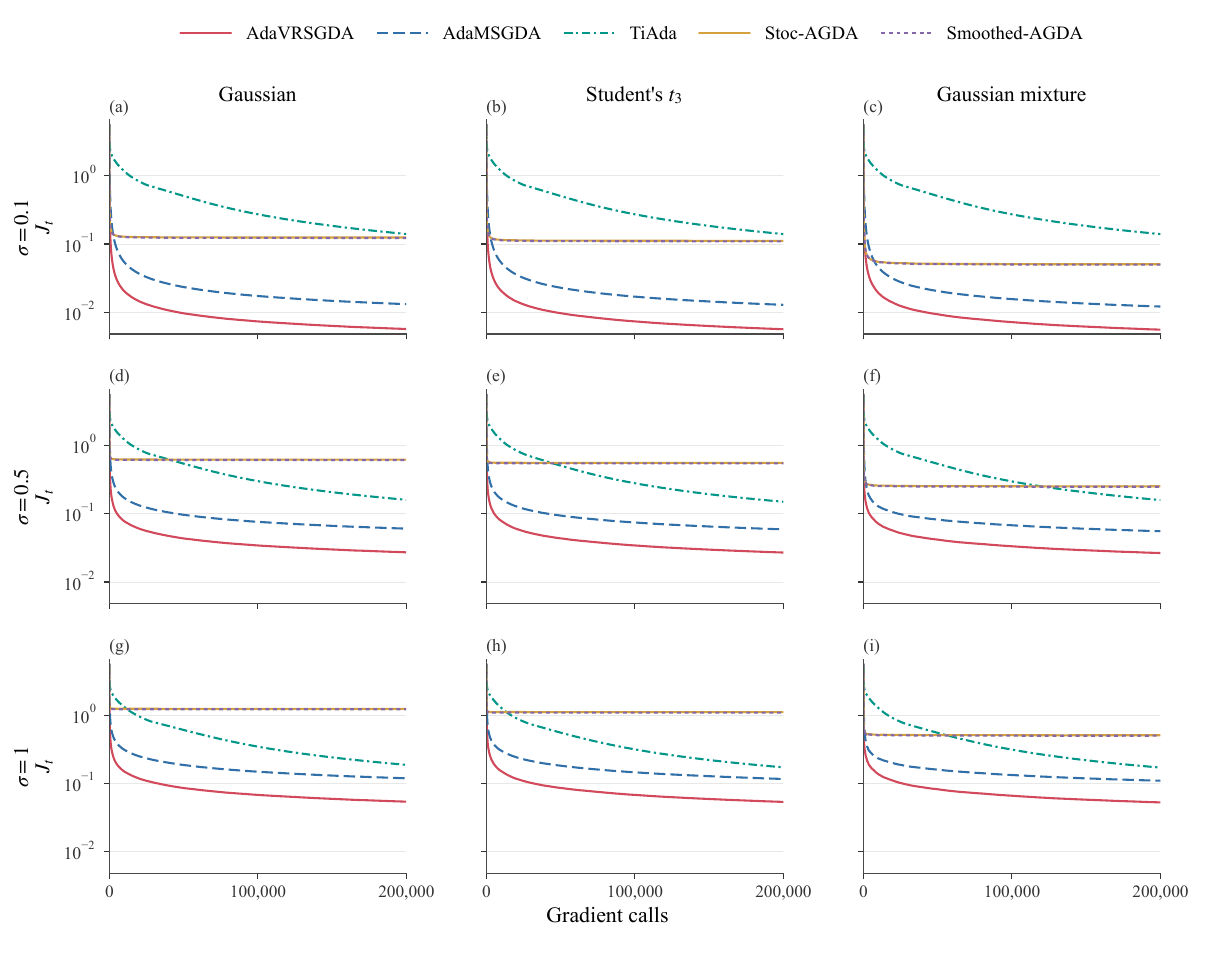}
    \caption{Convergence curves of $J_t$ for the McCormick game under different noise conditions.}
    \label{fig:mccormick}
\end{figure}

\begin{table}[htbp]
   \caption{Numerical results for $E_T$ on the McCormick game under different noise conditions.}
    \label{tab:mccormick}
    \resizebox{\textwidth}{!}{
        \begin{tabular}{llccccc}
            \toprule
            $\sigma$ & Noise & AdaVRSGDA & AdaMSGDA & TiAda & Stoc-AGDA & Smoothed-AGDA \\
            \midrule
            $0.1$ & Gaussian
                & $\boldsymbol{5.44\mathrm{e}{-3}}\pm2.80\mathrm{e}{-4}$
                & $1.24\mathrm{e}{-2}\pm1.04\mathrm{e}{-3}$
                & $1.38\mathrm{e}{-1}\pm2.16\mathrm{e}{-1}$
                & $8.22\mathrm{e}{-2}\pm2.31\mathrm{e}{-4}$
                & $7.88\mathrm{e}{-2}\pm2.31\mathrm{e}{-4}$ \\
            & Student's $t_3$
                & $\boldsymbol{5.43\mathrm{e}{-3}}\pm3.33\mathrm{e}{-4}$
                & $1.21\mathrm{e}{-2}\pm1.05\mathrm{e}{-3}$
                & $1.38\mathrm{e}{-1}\pm2.15\mathrm{e}{-1}$
                & $7.55\mathrm{e}{-2}\pm3.65\mathrm{e}{-4}$
                & $7.24\mathrm{e}{-2}\pm3.57\mathrm{e}{-4}$ \\
            & Mixture
                & $\boldsymbol{5.29\mathrm{e}{-3}}\pm3.40\mathrm{e}{-4}$
                & $1.15\mathrm{e}{-2}\pm1.15\mathrm{e}{-3}$
                & $1.37\mathrm{e}{-1}\pm2.16\mathrm{e}{-1}$
                & $3.72\mathrm{e}{-2}\pm6.55\mathrm{e}{-4}$
                & $3.63\mathrm{e}{-2}\pm6.46\mathrm{e}{-4}$ \\
            \midrule
            $0.5$ & Gaussian
                & $\boldsymbol{2.59\mathrm{e}{-2}}\pm1.31\mathrm{e}{-3}$
                & $5.61\mathrm{e}{-2}\pm1.81\mathrm{e}{-3}$
                & $1.60\mathrm{e}{-1}\pm2.17\mathrm{e}{-1}$
                & $4.10\mathrm{e}{-1}\pm9.87\mathrm{e}{-4}$
                & $3.93\mathrm{e}{-1}\pm9.57\mathrm{e}{-4}$ \\
            & Student's $t_3$
                & $\boldsymbol{2.58\mathrm{e}{-2}}\pm1.48\mathrm{e}{-3}$
                & $5.48\mathrm{e}{-2}\pm1.80\mathrm{e}{-3}$
                & $1.51\mathrm{e}{-1}\pm2.02\mathrm{e}{-1}$
                & $3.76\mathrm{e}{-1}\pm1.62\mathrm{e}{-3}$
                & $3.61\mathrm{e}{-1}\pm1.55\mathrm{e}{-3}$ \\
            & Mixture
                & $\boldsymbol{2.51\mathrm{e}{-2}}\pm1.64\mathrm{e}{-3}$
                & $5.23\mathrm{e}{-2}\pm2.21\mathrm{e}{-3}$
                & $1.59\mathrm{e}{-1}\pm2.16\mathrm{e}{-1}$
                & $1.85\mathrm{e}{-1}\pm3.20\mathrm{e}{-3}$
                & $1.81\mathrm{e}{-1}\pm3.14\mathrm{e}{-3}$ \\
            \midrule
            $1$ & Gaussian
                & $\boldsymbol{5.14\mathrm{e}{-2}}\pm2.63\mathrm{e}{-3}$
                & $1.10\mathrm{e}{-1}\pm3.17\mathrm{e}{-3}$
                & $1.88\mathrm{e}{-1}\pm2.29\mathrm{e}{-1}$
                & $8.17\mathrm{e}{-1}\pm1.95\mathrm{e}{-3}$
                & $7.84\mathrm{e}{-1}\pm1.89\mathrm{e}{-3}$ \\
            & Student's $t_3$
                & $\boldsymbol{5.12\mathrm{e}{-2}}\pm2.93\mathrm{e}{-3}$
                & $1.07\mathrm{e}{-1}\pm3.12\mathrm{e}{-3}$
                & $1.75\mathrm{e}{-1}\pm2.13\mathrm{e}{-1}$
                & $7.51\mathrm{e}{-1}\pm3.21\mathrm{e}{-3}$
                & $7.20\mathrm{e}{-1}\pm3.07\mathrm{e}{-3}$ \\
            & Mixture
                & $\boldsymbol{4.98\mathrm{e}{-2}}\pm3.28\mathrm{e}{-3}$
                & $1.03\mathrm{e}{-1}\pm3.79\mathrm{e}{-3}$
                & $1.73\mathrm{e}{-1}\pm2.13\mathrm{e}{-1}$
                & $3.74\mathrm{e}{-1}\pm6.47\mathrm{e}{-3}$
                & $3.64\mathrm{e}{-1}\pm6.34\mathrm{e}{-3}$ \\
            \bottomrule
        \end{tabular}
    }
\end{table}

\Cref{fig:mccormick} presents the convergence curves of $J_t$, and \Cref{tab:mccormick} reports the numerical results for $E_T$. AdaVRSGDA and AdaMSGDA, both equipped with variance reduction, achieve smaller mean values of the two stationarity measures than the other three algorithms. Across all nine experimental settings, AdaVRSGDA attains the lowest mean values of $J_T$ and $E_T$, with reductions of approximately $51.8\%$--$56.8\%$ and $51.7\%$--$55.9\%$, respectively, relative to AdaMSGDA. Although both stationarity measures increase with $\sigma$, AdaVRSGDA maintains relatively consistent performance across different noise distributions at each noise level. These results suggest that AdaVRSGDA is robust to variations in the noise distribution, maintaining stable performance without requiring any adjustment to its algorithmic parameters. 

\subsection{Nonconcave dual-PL problem}\label{subsec:dual_pl}

To evaluate AdaVRSGDA beyond the strongly concave setting, we construct a nonconvex-nonconcave minimax problem satisfying the global dual-PL condition. Consider the problem $\min\limits_{x\in\mathbb{R}^d}\max\limits_{y\in\mathbb{R}^d}f(x,y)$, where
\[
    f(x,y)=g(x)-h(y-x),
\]
with
\[
    g(x)=\frac{1}{2}\|x\|^2+2\sum_{i=1}^{d}\cos(x_i),\qquad
    h(u)=\frac{1}{2}\|u\|^2+\frac{3}{2}\sum_{i=1}^{d}(1-\cos(u_i)).
\]
Since $h(u)\geq 0$, with equality if and only if $u=0$, the unique maximizer is given by $y^*(x)=x$, and hence the envelope function is $\Phi(x)=g(x)$. At $(x,y)=(0,\pi\mathbf{1})$, where $\mathbf{1}$ denotes the all-ones vector, the Hessians satisfy $\nabla_{xx}^2f(x,y)=-\frac{1}{2}I_d$ and $\nabla_{yy}^2f(x,y)=\frac{1}{2}I_d$. Thus, $f$ is nonconvex in $x$ and nonconcave in $y$. Nevertheless, the inequalities $h(u)\leq\frac{5}{4}\|u\|^2$ and $\|\nabla h(u)\|\geq(1-\frac{3}{2\pi})\|u\|$ imply the global dual-PL condition with $\mu=\frac{2}{5}(1-\frac{3}{2\pi})^2>0$, independent of $d$.

We define the sample objective function as $F(z;\xi)=f(z)+A^\top(\mathbf{1}-\cos(x))+B^\top y$, where $\xi=(A,B)$ and $A$ and $B$ are independent random vectors drawn from $\mathcal{N}(0,I_d/d)$. The resulting stochastic gradient oracle is $G(z;\xi)=\nabla_z F(z;\xi)=\nabla f(z)+(A\odot\sin(x),B)$, where $\odot$ denotes the componentwise product.
Experiments are conducted with $d\in\{1,10,100,1000\}$ and two initializations: $y_1-x_1=\mathbf{1}$ and $y_1-x_1=\pi\mathbf{1}$, with $x_1=\mathbf{1}$ in both cases. These initializations correspond to regions of negative and positive dual curvature, respectively. We set the minibatch size to one and the stochastic gradient query budget to $2\times10^5$.

\begin{figure}[htbp]
    \centering
    \includegraphics[width=\textwidth]{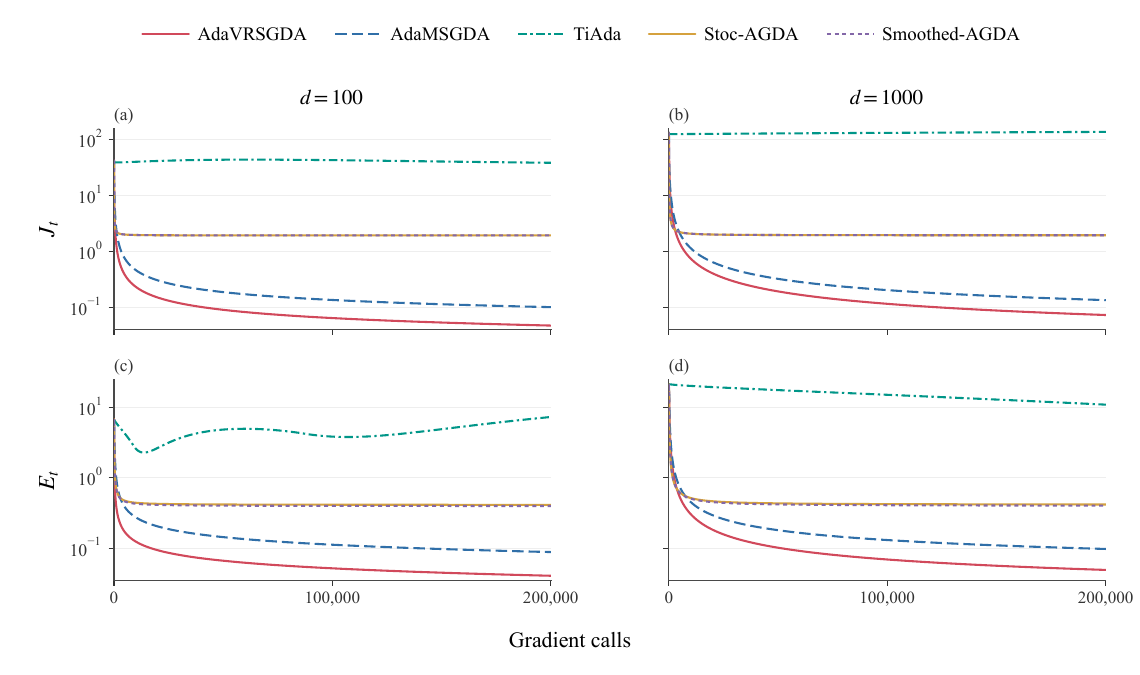}
    \caption{Convergence curves of $J_t$ and $E_t$ for the nonconcave dual-PL game with $d=100$ and $d=1000$ under the initialization $y_1-x_1=\pi\mathbf{1}$.}
    \label{fig:dual_pl}
\end{figure}

\begin{table}[htbp]
    \centering
    \caption{Numerical results for $J_T$ and $E_T$ on the nonconcave dual-PL game with different dimensions and initializations.}
    \label{tab:dual_pl}
    \resizebox{\textwidth}{!}{
        \begin{tabular}{llrrrr}
            \toprule
            Metric & Algorithm & $d=1$ & $d=10$ & $d=100$ & $d=1000$ \\
            \midrule
            \multicolumn{6}{l}{$y_1-x_1=\mathbf{1}$} \\
            \midrule
            $J_T$ & AdaVRSGDA
                & $\boldsymbol{3.80\mathrm{e}{-2}}\pm1.84\mathrm{e}{-3}$
                & $\boldsymbol{4.27\mathrm{e}{-2}}\pm6.75\mathrm{e}{-4}$
                & $\boldsymbol{4.49\mathrm{e}{-2}}\pm2.57\mathrm{e}{-4}$
                & $\boldsymbol{5.36\mathrm{e}{-2}}\pm6.87\mathrm{e}{-5}$ \\
            & AdaMSGDA
                & $8.10\mathrm{e}{-2}\pm1.75\mathrm{e}{-3}$
                & $9.07\mathrm{e}{-2}\pm5.58\mathrm{e}{-4}$
                & $9.60\mathrm{e}{-2}\pm2.41\mathrm{e}{-4}$
                & $1.19\mathrm{e}{-1}\pm6.25\mathrm{e}{-5}$ \\
            & TiAda
                & $2.75\mathrm{e}{0}\pm1.21\mathrm{e}{-2}$
                & $5.70\mathrm{e}{0}\pm2.44\mathrm{e}{-3}$
                & $4.21\mathrm{e}{1}\pm7.67\mathrm{e}{-4}$
                & $7.87\mathrm{e}{1}\pm8.29\mathrm{e}{-4}$ \\
            & Stoc-AGDA
                & $1.45\mathrm{e}{0}\pm3.14\mathrm{e}{-3}$
                & $1.87\mathrm{e}{0}\pm1.25\mathrm{e}{-3}$
                & $1.94\mathrm{e}{0}\pm4.28\mathrm{e}{-4}$
                & $1.95\mathrm{e}{0}\pm1.83\mathrm{e}{-4}$ \\
            & Smoothed-AGDA
                & $1.44\mathrm{e}{0}\pm3.10\mathrm{e}{-3}$
                & $1.87\mathrm{e}{0}\pm1.26\mathrm{e}{-3}$
                & $1.94\mathrm{e}{0}\pm4.29\mathrm{e}{-4}$
                & $1.95\mathrm{e}{0}\pm1.85\mathrm{e}{-4}$ \\
            \addlinespace
            $E_T$ & AdaVRSGDA
                & $\boldsymbol{3.30\mathrm{e}{-2}}\pm2.60\mathrm{e}{-3}$
                & $\boldsymbol{3.98\mathrm{e}{-2}}\pm1.03\mathrm{e}{-3}$
                & $\boldsymbol{4.10\mathrm{e}{-2}}\pm3.39\mathrm{e}{-4}$
                & $\boldsymbol{4.49\mathrm{e}{-2}}\pm9.72\mathrm{e}{-5}$ \\
            & AdaMSGDA
                & $6.50\mathrm{e}{-2}\pm2.20\mathrm{e}{-3}$
                & $8.22\mathrm{e}{-2}\pm9.81\mathrm{e}{-4}$
                & $8.66\mathrm{e}{-2}\pm3.18\mathrm{e}{-4}$
                & $9.30\mathrm{e}{-2}\pm8.31\mathrm{e}{-5}$ \\
            & TiAda
                & $1.62\mathrm{e}{0}\pm1.30\mathrm{e}{-2}$
                & $4.57\mathrm{e}{0}\pm1.28\mathrm{e}{-3}$
                & $8.33\mathrm{e}{0}\pm1.86\mathrm{e}{-3}$
                & $1.22\mathrm{e}{1}\pm2.54\mathrm{e}{-4}$ \\
            & Stoc-AGDA
                & $3.25\mathrm{e}{-1}\pm1.55\mathrm{e}{-3}$
                & $4.02\mathrm{e}{-1}\pm6.56\mathrm{e}{-4}$
                & $4.13\mathrm{e}{-1}\pm1.67\mathrm{e}{-4}$
                & $4.16\mathrm{e}{-1}\pm6.51\mathrm{e}{-5}$ \\
            & Smoothed-AGDA
                & $3.13\mathrm{e}{-1}\pm1.58\mathrm{e}{-3}$
                & $3.87\mathrm{e}{-1}\pm6.43\mathrm{e}{-4}$
                & $3.97\mathrm{e}{-1}\pm1.62\mathrm{e}{-4}$
                & $4.01\mathrm{e}{-1}\pm6.51\mathrm{e}{-5}$ \\
            \midrule
            \multicolumn{6}{l}{$y_1-x_1=\pi\mathbf{1}$} \\
            \midrule
            $J_T$ & AdaVRSGDA
                & $\boldsymbol{3.81\mathrm{e}{-2}}\pm1.90\mathrm{e}{-3}$
                & $\boldsymbol{4.33\mathrm{e}{-2}}\pm6.80\mathrm{e}{-4}$
                & $\boldsymbol{4.76\mathrm{e}{-2}}\pm2.49\mathrm{e}{-4}$
                & $\boldsymbol{7.35\mathrm{e}{-2}}\pm6.99\mathrm{e}{-5}$ \\
            & AdaMSGDA
                & $8.15\mathrm{e}{-2}\pm1.73\mathrm{e}{-3}$
                & $9.25\mathrm{e}{-2}\pm5.50\mathrm{e}{-4}$
                & $1.02\mathrm{e}{-1}\pm2.41\mathrm{e}{-4}$
                & $1.36\mathrm{e}{-1}\pm5.69\mathrm{e}{-5}$ \\
            & TiAda
                & $2.95\mathrm{e}{0}\pm3.48\mathrm{e}{-2}$
                & $8.91\mathrm{e}{0}\pm3.42\mathrm{e}{-3}$
                & $3.86\mathrm{e}{1}\pm1.59\mathrm{e}{-3}$
                & $1.38\mathrm{e}{2}\pm1.08\mathrm{e}{-5}$ \\
            & Stoc-AGDA
                & $1.45\mathrm{e}{0}\pm3.14\mathrm{e}{-3}$
                & $1.87\mathrm{e}{0}\pm1.25\mathrm{e}{-3}$
                & $1.94\mathrm{e}{0}\pm4.28\mathrm{e}{-4}$
                & $1.95\mathrm{e}{0}\pm1.83\mathrm{e}{-4}$ \\
            & Smoothed-AGDA
                & $1.44\mathrm{e}{0}\pm3.13\mathrm{e}{-3}$
                & $1.87\mathrm{e}{0}\pm1.26\mathrm{e}{-3}$
                & $1.94\mathrm{e}{0}\pm4.29\mathrm{e}{-4}$
                & $1.95\mathrm{e}{0}\pm1.85\mathrm{e}{-4}$ \\
            \addlinespace
            $E_T$ & AdaVRSGDA
                & $\boldsymbol{3.33\mathrm{e}{-2}}\pm2.56\mathrm{e}{-3}$
                & $\boldsymbol{3.96\mathrm{e}{-2}}\pm1.06\mathrm{e}{-3}$
                & $\boldsymbol{4.04\mathrm{e}{-2}}\pm3.77\mathrm{e}{-4}$
                & $\boldsymbol{4.89\mathrm{e}{-2}}\pm1.21\mathrm{e}{-4}$ \\
            & AdaMSGDA
                & $6.48\mathrm{e}{-2}\pm2.31\mathrm{e}{-3}$
                & $8.26\mathrm{e}{-2}\pm1.00\mathrm{e}{-3}$
                & $8.79\mathrm{e}{-2}\pm3.19\mathrm{e}{-4}$
                & $9.73\mathrm{e}{-2}\pm8.32\mathrm{e}{-5}$ \\
            & TiAda
                & $1.86\mathrm{e}{0}\pm2.17\mathrm{e}{-2}$
                & $8.74\mathrm{e}{0}\pm6.91\mathrm{e}{-3}$
                & $7.35\mathrm{e}{0}\pm1.88\mathrm{e}{-3}$
                & $1.10\mathrm{e}{1}\pm1.63\mathrm{e}{-4}$ \\
            & Stoc-AGDA
                & $3.25\mathrm{e}{-1}\pm1.66\mathrm{e}{-3}$
                & $4.02\mathrm{e}{-1}\pm6.56\mathrm{e}{-4}$
                & $4.13\mathrm{e}{-1}\pm1.67\mathrm{e}{-4}$
                & $4.18\mathrm{e}{-1}\pm6.50\mathrm{e}{-5}$ \\
            & Smoothed-AGDA
                & $3.13\mathrm{e}{-1}\pm1.67\mathrm{e}{-3}$
                & $3.87\mathrm{e}{-1}\pm6.42\mathrm{e}{-4}$
                & $3.98\mathrm{e}{-1}\pm1.62\mathrm{e}{-4}$
                & $4.02\mathrm{e}{-1}\pm6.51\mathrm{e}{-5}$ \\
            \bottomrule
        \end{tabular}
    }
\end{table}

\Cref{fig:dual_pl} presents the convergence curves for $d=100$ and $d=1000$, and \Cref{tab:dual_pl} summarizes the numerical results for all tested dimensions and both initializations. AdaVRSGDA consistently achieves the lowest mean values of $J_T$ and $E_T$, followed by AdaMSGDA. As the dimension increases, the difference in $J_T$ between the two initializations becomes more pronounced for AdaVRSGDA, whereas the corresponding difference in $E_T$ remains relatively small. In particular, for $d=1000$ with $y_1-x_1=\pi\mathbf{1}$, AdaVRSGDA achieves reductions of approximately $45.8\%$ in $J_T$ and $49.7\%$ in $E_T$ compared with AdaMSGDA. These results demonstrate the effectiveness of AdaVRSGDA in solving nonconcave dual-PL problems across different dimensions and initializations, using a common parameter configuration.

\subsection{Robust regression }\label{subsec:regression}

We further evaluate AdaVRSGDA on robust regression problems using five datasets from the UCI Machine Learning Repository\footnote{\url{https://archive.ics.uci.edu/}}: Abalone, Concrete Compressive Strength, Airfoil Self-Noise, Combined Cycle Power Plant (CCPP), and Superconductivity. \Cref{tab:datasets} summarizes the sizes of these problems. Here, $n$ denotes the number of training samples used to construct the objective function, and $d_x$ and $d_y$ denote the dimensions of the primal and dual variables, respectively.

\begin{table}[htbp]
    \centering
    \caption{Problem sizes for robust regression on five UCI datasets.}
    \label{tab:datasets}
    \begin{tabular}{lrrr}
        \toprule
        Dataset & $n$ & $d_x$ & $d_y$ \\
        \midrule
        Abalone           & 2506  & 11 & 12 \\
        Concrete          & 620   & 9  & 10 \\
        Airfoil           & 902   & 6  & 7  \\
        CCPP              & 5739  & 5  & 6  \\
        Superconductivity & 12758 & 82 & 83 \\
        \bottomrule
    \end{tabular}
\end{table}

Motivated by the robust regression formulation in \citet{Ma2026RegularizedNewton}, we consider the minimax problem $\min\limits_{x\in\mathbb{R}^{d_x}}\max\limits_{y\in\mathbb{R}^{d_y}}f(x,y)$, where
\[
    f(x,y)=\frac{1}{n}\sum_{i=1}^{n}\ell(a_i^\top x-r_i-q_i^\top y)+\frac{\rho_x}{2}\|x\|^2-\frac{\rho_y}{2}\|y\|^2.
\]
Here, $\ell(s)=s^2/(1+s^2)$ is the loss function, $a_i$ denotes the standardized feature vector augmented with an intercept, $r_i$ is the standardized response, and $q_i=(a_i^\top,r_i)^\top$. The categorical feature in the Abalone dataset is one-hot encoded, and all features and responses are standardized using the means and standard deviations computed from the training set. Let $A$ and $Q$ denote the matrices whose rows are $a_i^\top$ and $q_i^\top$, respectively. We set $\rho_x=0.01$ and $\rho_y=2\lambda_{\max}(Q^\top Q/n)+1$. With this choice of regularization parameters, $f$ is nonconvex in $x$ and $1$-strongly concave in $y$, and hence satisfies the dual-PL condition.

For a uniformly sampled index $i\in\{1,\ldots,n\}$, define the sample objective function as $F(z;i)=\ell(a_i^\top x-r_i-q_i^\top y)+\frac{\rho_x}{2}\|x\|^2-\frac{\rho_y}{2}\|y\|^2$. The resulting stochastic gradient oracle is given by $G(z;i)=\nabla_z F(z;i)$. To account for different curvature scales across datasets, we adopt a common blockwise reparameterization with $u=\sqrt{L_x}\,x$ and $v=\sqrt{\rho_y}\,y$, where $L_x=\rho_x+2\lambda_{\max}(A^\top A/n)$. All algorithms are applied to the transformed objective $\widetilde{f}(u,v)=f(u/\sqrt{L_x},v/\sqrt{\rho_y})$, while $J_T$ and $E_T$ are evaluated on the full training set in the original coordinates. Both primal and dual variables are initialized at zero. At each iteration, samples are drawn uniformly with replacement from the fixed training set. The minibatch size is set to $16$, and the total stochastic gradient query budget is $1.6\times10^5$. 

The parameters of the competing algorithms are chosen based on the recommendations in the corresponding literature \citep{Li2022TiAda,Yang2022SingleLoop,Huang2025AdaMSGDA} and preliminary numerical experiments. Let $L_u=1$ and $L_v=1+2\lambda_{\max}(Q^\top Q/n)/\rho_y$ denote the block smoothness constants of the rescaled objective function. For AdaMSGDA, we set $k=1$, $m=27$, $c_1=c_2=0.2$, $\tau=0.9$, $\rho=0.8$, $\gamma=0.45\rho/(\eta_1L_u)$, and $\lambda=0.85\rho/(\eta_1L_v)$, where $\eta_1=k/(m+1)^{1/3}$. For TiAda, we use $\eta_x=1.2/L_u$, $\eta_y=0.1/L_v$, $\alpha=0.6$, $\beta=0.4$, and $v_0^x=v_0^y=1$. The stepsizes for Stoc-AGDA are set to $\tau_1=0.12/L_u$ and $\tau_2=0.25/L_v$, while those for Smoothed-AGDA are set to $\tau_1=0.28/(L_u+p)$ and $\tau_2=0.35/L_v$, with $p=2L_u$ and $\beta=0.975$. AdaVRSGDA uses the same algorithmic parameter settings as in the preceding two experiments.

\begin{figure}[htbp]
    \centering
    \includegraphics[width=\textwidth]{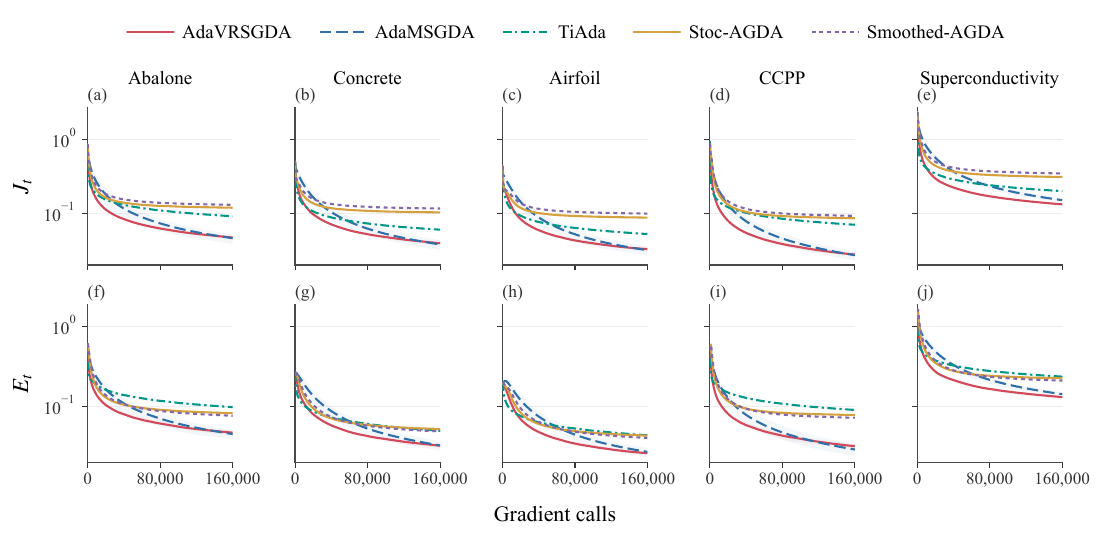}
    \caption{Convergence curves of $J_t$ (top row) and $E_t$ (bottom row) for robust regression on five UCI datasets.}
    \label{fig:regression}
\end{figure}

\begin{table}[htbp]
    \centering
   \caption{Numerical results for $J_T$ and $E_T$ on five UCI datasets.}
    \label{tab:regression}
    \resizebox{\textwidth}{!}{
        \begin{tabular}{lrrrrr}
            \toprule
            Algorithm & \multicolumn{1}{c}{Abalone} & \multicolumn{1}{c}{Concrete} & \multicolumn{1}{c}{Airfoil} & \multicolumn{1}{c}{CCPP} & \multicolumn{1}{c}{Superconductivity} \\
            \midrule
            \multicolumn{6}{l}{$J_T$} \\
            \midrule
            AdaVRSGDA
                & $4.66\mathrm{e}{-2}\pm2.86\mathrm{e}{-3}$
                & $3.93\mathrm{e}{-2}\pm2.26\mathrm{e}{-3}$
                & $3.27\mathrm{e}{-2}\pm2.36\mathrm{e}{-3}$
                & $2.78\mathrm{e}{-2}\pm1.97\mathrm{e}{-3}$
                & $\boldsymbol{1.31\mathrm{e}{-1}}\pm4.44\mathrm{e}{-3}$ \\
            AdaMSGDA
                & $\boldsymbol{4.31\mathrm{e}{-2}}\pm1.18\mathrm{e}{-2}$
                & $\boldsymbol{3.83\mathrm{e}{-2}}\pm7.91\mathrm{e}{-3}$
                & $\boldsymbol{3.09\mathrm{e}{-2}}\pm6.45\mathrm{e}{-3}$
                & $\boldsymbol{2.69\mathrm{e}{-2}}\pm7.99\mathrm{e}{-3}$
                & $1.54\mathrm{e}{-1}\pm4.84\mathrm{e}{-2}$ \\
            TiAda
                & $9.00\mathrm{e}{-2}\pm2.37\mathrm{e}{-3}$
                & $6.08\mathrm{e}{-2}\pm1.43\mathrm{e}{-3}$
                & $5.26\mathrm{e}{-2}\pm1.13\mathrm{e}{-3}$
                & $7.02\mathrm{e}{-2}\pm1.74\mathrm{e}{-3}$
                & $1.99\mathrm{e}{-1}\pm4.77\mathrm{e}{-3}$ \\
            Stoc-AGDA
                & $1.18\mathrm{e}{-1}\pm2.23\mathrm{e}{-3}$
                & $1.03\mathrm{e}{-1}\pm1.16\mathrm{e}{-3}$
                & $8.76\mathrm{e}{-2}\pm1.12\mathrm{e}{-3}$
                & $8.56\mathrm{e}{-2}\pm1.49\mathrm{e}{-3}$
                & $3.10\mathrm{e}{-1}\pm5.08\mathrm{e}{-3}$ \\
            Smoothed-AGDA
                & $1.29\mathrm{e}{-1}\pm2.11\mathrm{e}{-3}$
                & $1.16\mathrm{e}{-1}\pm1.15\mathrm{e}{-3}$
                & $9.93\mathrm{e}{-2}\pm1.08\mathrm{e}{-3}$
                & $9.22\mathrm{e}{-2}\pm1.47\mathrm{e}{-3}$
                & $3.46\mathrm{e}{-1}\pm4.83\mathrm{e}{-3}$ \\
            \midrule
            \multicolumn{6}{l}{$E_T$} \\
            \midrule
            AdaVRSGDA
                & $4.56\mathrm{e}{-2}\pm3.47\mathrm{e}{-3}$
                & $\boldsymbol{3.18\mathrm{e}{-2}}\pm2.13\mathrm{e}{-3}$
                & $\boldsymbol{2.57\mathrm{e}{-2}}\pm2.43\mathrm{e}{-3}$
                & $3.17\mathrm{e}{-2}\pm3.22\mathrm{e}{-3}$
                & $\boldsymbol{1.27\mathrm{e}{-1}}\pm6.64\mathrm{e}{-3}$ \\
            AdaMSGDA
                & $\boldsymbol{4.20\mathrm{e}{-2}}\pm1.01\mathrm{e}{-2}$
                & $3.25\mathrm{e}{-2}\pm6.38\mathrm{e}{-3}$
                & $2.63\mathrm{e}{-2}\pm5.41\mathrm{e}{-3}$
                & $\boldsymbol{2.79\mathrm{e}{-2}}\pm8.10\mathrm{e}{-3}$
                & $1.41\mathrm{e}{-1}\pm3.77\mathrm{e}{-2}$ \\
            TiAda
                & $9.53\mathrm{e}{-2}\pm2.87\mathrm{e}{-3}$
                & $4.95\mathrm{e}{-2}\pm1.37\mathrm{e}{-3}$
                & $4.30\mathrm{e}{-2}\pm1.00\mathrm{e}{-3}$
                & $8.96\mathrm{e}{-2}\pm2.54\mathrm{e}{-3}$
                & $2.33\mathrm{e}{-1}\pm6.23\mathrm{e}{-3}$ \\
            Stoc-AGDA
                & $7.99\mathrm{e}{-2}\pm2.39\mathrm{e}{-3}$
                & $5.19\mathrm{e}{-2}\pm1.11\mathrm{e}{-3}$
                & $4.24\mathrm{e}{-2}\pm1.08\mathrm{e}{-3}$
                & $7.72\mathrm{e}{-2}\pm2.16\mathrm{e}{-3}$
                & $2.23\mathrm{e}{-1}\pm6.55\mathrm{e}{-3}$ \\
            Smoothed-AGDA
                & $7.44\mathrm{e}{-2}\pm2.21\mathrm{e}{-3}$
                & $4.83\mathrm{e}{-2}\pm1.08\mathrm{e}{-3}$
                & $3.98\mathrm{e}{-2}\pm1.12\mathrm{e}{-3}$
                & $7.12\mathrm{e}{-2}\pm2.05\mathrm{e}{-3}$
                & $2.09\mathrm{e}{-1}\pm6.65\mathrm{e}{-3}$ \\
            \bottomrule
        \end{tabular}
    }
\end{table}

\Cref{fig:regression} and \Cref{tab:regression} present the convergence curves and numerical results, respectively. Across all five datasets, AdaVRSGDA consistently achieves lower mean values of $J_T$ and $E_T$ than TiAda, Stoc-AGDA, and Smoothed-AGDA. Compared with AdaMSGDA, AdaVRSGDA achieves comparable results on the first four datasets and reduces the mean $J_T$ and $E_T$ by approximately $15.0\%$ and $9.8\%$, respectively, on Superconductivity, the largest dataset considered. Moreover, AdaVRSGDA exhibits smaller sample standard deviations than AdaMSGDA for both stationarity measures across all five datasets. Overall, these results demonstrate the competitive performance of AdaVRSGDA under the prescribed query budget, with the same algorithmic parameter settings as those used in the synthetic experiments.

\section{Discussion and conclusion}
\label{sec:conclusion}

We proposed AdaVRSGDA for stochastic nonconvex–PL minimax optimization, combining recursive gradient estimation with adaptive primal and dual stepsizes. The algorithm requires no prior knowledge of problem-dependent constants or the total number of iterations. Under the stated problem assumptions, with an unbiased stochastic gradient oracle satisfying mean-square smoothness and a uniform variance bound, we established a stochastic gradient complexity of $\widetilde O(\varepsilon^{-3})$. This complexity guarantee holds for any choice of algorithmic parameters within their prescribed ranges, without requiring globally bounded stochastic gradients or an a priori upper bound on the envelope.

Numerical experiments on synthetic minimax problems and robust regression demonstrate that AdaVRSGDA achieves competitive performance compared with existing methods and exhibits robustness across different noise distributions, without tuning its algorithmic parameters to the noise distribution. Future work will focus on further improving the numerical performance of the method and establishing last-iterate convergence guarantees.

\vspace{1cm}
\noindent\textbf{Funding}
The research of Na Huang was partially supported by the National Natural Science Foundation of China (Grant No. 12001531).

\medskip
\noindent\textbf{Data Availability}
The data supporting the findings of this study are available from the corresponding author upon reasonable request.

\section*{Declarations}

\noindent\textbf{Conflict of Interest}
The authors declare that they have no competing interests.

\begingroup
\small
\setlength{\bibsep}{3pt}
\interlinepenalty=10000
\bibliographystyle{plainnat}
\bibliography{references}

@article{Robbins1951,
  author = {Robbins, Herbert and Monro, Sutton},
  title = {A Stochastic Approximation Method},
  journal = {The Annals of Mathematical Statistics},
  volume = {22},
  number = {3},
  pages = {400--407},
  year = {1951},
  doi = {10.1214/aoms/1177729586},
}

@unpublished{Pan2025AdaFM,
  author = {Pan, Xiaokang and Liu, Jin and Kan, Shichao and Duan, Junwen and Qu, Zhe},
  title = {{AdaFM}: Adaptive Variance-Reduced Algorithm for Stochastic Minimax Optimization},
  year = {2025},
  url = {https://openreview.net/forum?id=Nh1ZH61OqF},
  note = {OpenReview manuscript},
}

@article{Nemirovski2009,
  author = {Nemirovski, Arkadi and Juditsky, Anatoli and Lan, Guanghui and Shapiro, Alexander},
  title = {Robust Stochastic Approximation Approach to Stochastic Programming},
  journal = {SIAM Journal on Optimization},
  volume = {19},
  number = {4},
  pages = {1574--1609},
  year = {2009},
  doi = {10.1137/070704277},
}

@article{Bottou2018,
  author = {Bottou, L{\'e}on and Curtis, Frank E. and Nocedal, Jorge},
  title = {Optimization Methods for Large-Scale Machine Learning},
  journal = {SIAM Review},
  volume = {60},
  number = {2},
  pages = {223--311},
  year = {2018},
  doi = {10.1137/16M1080173},
}

@article{Duchi2011,
  author = {Duchi, John and Hazan, Elad and Singer, Yoram},
  title = {Adaptive Subgradient Methods for Online Learning and Stochastic Optimization},
  journal = {Journal of Machine Learning Research},
  volume = {12},
  number = {61},
  pages = {2121--2159},
  year = {2011},
}

@inproceedings{Kingma2015,
  author = {Kingma, Diederik P. and Ba, Jimmy},
  title = {{Adam}: A Method for Stochastic Optimization},
  booktitle = {International Conference on Learning Representations},
  year = {2015},
}

@inproceedings{Reddi2018,
  author = {Reddi, Sashank J. and Kale, Satyen and Kumar, Sanjiv},
  title = {On the Convergence of {Adam} and Beyond},
  booktitle = {International Conference on Learning Representations},
  year = {2018},
}

@inproceedings{Ward2019,
  author = {Ward, Rachel and Wu, Xiaoxia and Bottou, L{\'e}on},
  title = {{AdaGrad} Stepsizes: Sharp Convergence Over Nonconvex Landscapes},
  booktitle = {Proceedings of the 36th International Conference on Machine Learning},
  series = {Proceedings of Machine Learning Research},
  volume = {97},
  pages = {6677--6686},
  year = {2019},
  publisher = {PMLR},
}

@inproceedings{LiOrabona2019,
  author = {Li, Xiaoyu and Orabona, Francesco},
  title = {On the Convergence of Stochastic Gradient Descent with Adaptive Stepsizes},
  booktitle = {Proceedings of the 22nd International Conference on Artificial Intelligence and Statistics},
  series = {Proceedings of Machine Learning Research},
  volume = {89},
  pages = {983--992},
  year = {2019},
  publisher = {PMLR},
}

@inproceedings{Levy2021,
  author = {Levy, Kfir and Kavis, Ali and Cevher, Volkan},
  title = {{STORM+}: Fully Adaptive {SGD} with Recursive Momentum for Nonconvex Optimization},
  booktitle = {Advances in Neural Information Processing Systems},
  volume = {34},
  pages = {20571--20582},
  year = {2021},
}

@misc{Liu2022MetaStorm,
  author = {Liu, Zijian and Nguyen, Ta Duy and Nguyen, Thien Hang and Ene, Alina and Nguyen, Huy L.},
  title = {{META-STORM}: Generalized Fully-Adaptive Variance Reduced {SGD} for Unbounded Functions},
  year = {2022},
  howpublished = {arXiv preprint arXiv:2209.14853v1},
  archivePrefix = {arXiv},
  eprint = {2209.14853v1},
  doi = {10.48550/arXiv.2209.14853},
  url = {https://arxiv.org/abs/2209.14853v1},
}

@inproceedings{Jiang2024AdaStorm,
  author = {Jiang, Wei and Yang, Sifan and Wang, Yibo and Zhang, Lijun},
  title = {Adaptive Variance Reduction for Stochastic Optimization under Weaker Assumptions},
  booktitle = {Advances in Neural Information Processing Systems},
  volume = {37},
  pages = {22047--22080},
  year = {2024},
  doi = {10.52202/079017-0694},
}

@inproceedings{Cutkosky2019STORM,
  author = {Cutkosky, Ashok and Orabona, Francesco},
  title = {Momentum-Based Variance Reduction in Non-Convex {SGD}},
  booktitle = {Advances in Neural Information Processing Systems},
  volume = {32},
  year = {2019},
}

@inproceedings{Johnson2013,
  author = {Johnson, Rie and Zhang, Tong},
  title = {Accelerating Stochastic Gradient Descent using Predictive Variance Reduction},
  booktitle = {Advances in Neural Information Processing Systems},
  volume = {26},
  year = {2013},
}

@inproceedings{Nguyen2017,
  author = {Nguyen, Lam M. and Liu, Jie and Scheinberg, Katya and Tak{\'a}{\v{c}}, Martin},
  title = {{SARAH}: A Novel Method for Machine Learning Problems Using Stochastic Recursive Gradient},
  booktitle = {Proceedings of the 34th International Conference on Machine Learning},
  series = {Proceedings of Machine Learning Research},
  volume = {70},
  pages = {2613--2621},
  year = {2017},
  publisher = {PMLR},
}

@inproceedings{Fang2018,
  author = {Fang, Cong and Li, Chris Junchi and Lin, Zhouchen and Zhang, Tong},
  title = {{SPIDER}: Near-Optimal Non-Convex Optimization via Stochastic Path-Integrated Differential Estimator},
  booktitle = {Advances in Neural Information Processing Systems},
  volume = {31},
  year = {2018},
}

@inproceedings{Wang2019SpiderBoost,
  author = {Wang, Zhe and Ji, Kaiyi and Zhou, Yi and Liang, Yingbin and Tarokh, Vahid},
  title = {{SpiderBoost} and Momentum: Faster Variance Reduction Algorithms},
  booktitle = {Advances in Neural Information Processing Systems},
  volume = {32},
  year = {2019},
}

@inproceedings{Nouiehed2019PLGames,
  author = {Nouiehed, Maher and Sanjabi, Maziar and Huang, Tianjian and Lee, Jason D. and Razaviyayn, Meisam},
  title = {Solving a Class of Non-Convex Min-Max Games Using Iterative First Order Methods},
  booktitle = {Advances in Neural Information Processing Systems},
  volume = {32},
  year = {2019},
}

@misc{Karimi2016PL,
  author = {Karimi, Hamed and Nutini, Julie and Schmidt, Mark},
  title = {Linear Convergence of Gradient and Proximal-Gradient Methods Under the {Polyak--\L{}ojasiewicz} Condition},
  year = {2016},
  howpublished = {arXiv preprint arXiv:1608.04636v4},
  archivePrefix = {arXiv},
  eprint = {1608.04636v4},
  doi = {10.48550/arXiv.1608.04636},
  url = {https://arxiv.org/abs/1608.04636v4},
  note = {Revised 12 September 2020},
}

@inproceedings{Yang2020PL,
  author = {Yang, Junchi and Kiyavash, Negar and He, Niao},
  title = {Global Convergence and Variance Reduction for a Class of Nonconvex-Nonconcave Minimax Problems},
  booktitle = {Advances in Neural Information Processing Systems},
  volume = {33},
  pages = {1153--1165},
  year = {2020},
}

@inproceedings{Yang2022SingleLoop,
  author = {Yang, Junchi and Orvieto, Antonio and Lucchi, Aurelien and He, Niao},
  title = {Faster Single-loop Algorithms for Minimax Optimization without Strong Concavity},
  booktitle = {Proceedings of the 25th International Conference on Artificial Intelligence and Statistics},
  series = {Proceedings of Machine Learning Research},
  volume = {151},
  pages = {5485--5517},
  year = {2022},
  publisher = {PMLR},
}

@inproceedings{Luo2020SREDA,
  author = {Luo, Luo and Ye, Haishan and Huang, Zhichao and Zhang, Tong},
  title = {Stochastic Recursive Gradient Descent Ascent for Stochastic Nonconvex-Strongly-Concave Minimax Problems},
  booktitle = {Advances in Neural Information Processing Systems},
  volume = {33},
  pages = {20566--20577},
  year = {2020},
}

@article{Huang2022Acc,
  author = {Huang, Feihu and Gao, Shangqian and Pei, Jian and Huang, Heng},
  title = {Accelerated Zeroth-Order and First-Order Momentum Methods from Mini to Minimax Optimization},
  journal = {Journal of Machine Learning Research},
  volume = {23},
  number = {36},
  pages = {1--70},
  year = {2022},
}

@article{Lin2025Timescale,
  author = {Lin, Tianyi and Jin, Chi and Jordan, Michael I.},
  title = {Two-Timescale Gradient Descent Ascent Algorithms for Nonconvex Minimax Optimization},
  journal = {Journal of Machine Learning Research},
  volume = {26},
  number = {11},
  pages = {1--45},
  year = {2025},
}

@inproceedings{Li2022TiAda,
  author = {Li, Xiang and Yang, Junchi and He, Niao},
  title = {{TiAda}: A Time-scale Adaptive Algorithm for Nonconvex Minimax Optimization},
  booktitle = {International Conference on Learning Representations},
  year = {2023},
}

@inproceedings{Yang2022NeAda,
  author = {Yang, Junchi and Li, Xiang and He, Niao},
  title = {Nest Your Adaptive Algorithm for Parameter-Agnostic Nonconvex Minimax Optimization},
  booktitle = {Advances in Neural Information Processing Systems},
  volume = {35},
  pages = {11202--11216},
  year = {2022},
}

@inproceedings{Huang2023AdaGDA,
  author = {Huang, Feihu and Wu, Xidong and Hu, Zhengmian},
  title = {{AdaGDA}: Faster Adaptive Gradient Descent Ascent Methods for Minimax Optimization},
  booktitle = {Proceedings of the 26th International Conference on Artificial Intelligence and Statistics},
  series = {Proceedings of Machine Learning Research},
  volume = {206},
  pages = {2365--2389},
  year = {2023},
  publisher = {PMLR},
}

@inproceedings{Huang2025AdaMSGDA,
  author = {Huang, Feihu and Xuan, Chunyu and Wang, Xinrui and Zhang, Siqi and Chen, Songcan},
  title = {Enhanced Adaptive Gradient Algorithms for Nonconvex-{PL} Minimax Optimization},
  booktitle = {Proceedings of the 28th International Conference on Artificial Intelligence and Statistics},
  series = {Proceedings of Machine Learning Research},
  volume = {258},
  pages = {3439--3447},
  year = {2025},
  publisher = {PMLR},
}

@article{Wang2026VRGDA,
  author = {Wang, Ziqi and Wang, Junlin and Xu, Zi},
  title = {A Variance Reduced Gradient Descent Ascent Algorithm for a Class of Nonconvex-Nonconcave Minimax Problems},
  journal = {Operations Research Transactions},
  volume = {30},
  number = {1},
  pages = {197--206},
  year = {2026},
  doi = {10.15960/j.cnki.issn.1007-6093.2026.01.014},
}

@article{Zhang2024AGDA,
  author = {Zhang, Xuan and Xu, Qiushui and Aybat, Necdet Serhat},
  title = {{AGDA+}: Proximal Alternating Gradient Descent Ascent Method with a Nonmonotone Adaptive Step-Size Search for Nonconvex Minimax Problems},
  journal = {SIAM Journal on Optimization},
  volume = {36},
  number = {4},
  pages = {2351--2386},
  year = {2026},
  doi = {10.1137/24M1692277},
}

@inproceedings{Goodfellow2014,
  author = {Goodfellow, Ian J. and Pouget-Abadie, Jean and Mirza, Mehdi and Xu, Bing and Warde-Farley, David and Ozair, Sherjil and Courville, Aaron and Bengio, Yoshua},
  title = {Generative Adversarial Nets},
  booktitle = {Advances in Neural Information Processing Systems},
  volume = {27},
  year = {2014},
}

@inproceedings{Arjovsky2017,
  author = {Arjovsky, Martin and Chintala, Soumith and Bottou, L{\'e}on},
  title = {Wasserstein Generative Adversarial Networks},
  booktitle = {Proceedings of the 34th International Conference on Machine Learning},
  series = {Proceedings of Machine Learning Research},
  volume = {70},
  pages = {214--223},
  year = {2017},
  publisher = {PMLR},
}

@inproceedings{Gulrajani2017,
  author = {Gulrajani, Ishaan and Ahmed, Faruk and Arjovsky, Martin and Dumoulin, Vincent and Courville, Aaron C.},
  title = {Improved Training of Wasserstein {GANs}},
  booktitle = {Advances in Neural Information Processing Systems},
  volume = {30},
  year = {2017},
}

@article{Rafique2022,
  author = {Rafique, Hassan and Liu, Mingrui and Lin, Qihang and Yang, Tianbao},
  title = {Weakly-Convex--Concave Min--Max Optimization: Provable Algorithms and Applications in Machine Learning},
  journal = {Optimization Methods and Software},
  volume = {37},
  number = {3},
  pages = {1087--1121},
  year = {2022},
  doi = {10.1080/10556788.2021.1895152},
}

@misc{Ma2026RegularizedNewton,
  author = {Ma, Bohao and Xiao, Nachuan and Zhang, Junyu},
  title = {A Single-Loop Regularized {Newton} Method for Nonconvex-Strongly-Concave Minimax Optimization},
  year = {2026},
  howpublished = {arXiv preprint arXiv:2606.07003v1},
  archivePrefix = {arXiv},
  eprint = {2606.07003v1},
  primaryClass = {math.OC},
  doi = {10.48550/arXiv.2606.07003},
  url = {https://arxiv.org/abs/2606.07003v1},
}

@inproceedings{Lin2020GDA,
  author = {Lin, Tianyi and Jin, Chi and Jordan, Michael},
  title = {On Gradient Descent Ascent for Nonconvex-Concave Minimax Problems},
  booktitle = {Proceedings of the 37th International Conference on Machine Learning},
  series = {Proceedings of Machine Learning Research},
  volume = {119},
  pages = {6083--6093},
  year = {2020},
  publisher = {PMLR},
}

@article{Bot2023Alternating,
  author = {Bo{\c{t}}, Radu Ioan and B{\"o}hm, Axel},
  title = {Alternating Proximal-Gradient Steps for (Stochastic) Nonconvex-Concave Minimax Problems},
  journal = {SIAM Journal on Optimization},
  volume = {33},
  number = {3},
  pages = {1884--1913},
  year = {2023},
  doi = {10.1137/21M1465470},
}

@inproceedings{Madry2018,
  author = {Madry, Aleksander and Makelov, Aleksandar and Schmidt, Ludwig and Tsipras, Dimitris and Vladu, Adrian},
  title = {Towards Deep Learning Models Resistant to Adversarial Attacks},
  booktitle = {International Conference on Learning Representations},
  year = {2018},
}

@article{ZhangXu2025FORMDA,
  author = {Zhang, Huiling and Xu, Zi},
  title = {An accelerated first-order regularized momentum descent ascent algorithm for stochastic nonconvex-concave minimax problems},
  journal = {Computational Optimization and Applications},
  volume = {90},
  number = {2},
  pages = {557--582},
  year = {2025},
  doi = {10.1007/s10589-024-00638-9},
}

@inproceedings{Jin2020MaxOracle,
  author = {Jin, Chi and Netrapalli, Praneeth and Jordan, Michael},
  title = {What is Local Optimality in Nonconvex-Nonconcave Minimax Optimization?},
  booktitle = {Proceedings of the 37th International Conference on Machine Learning},
  series = {Proceedings of Machine Learning Research},
  volume = {119},
  pages = {4880--4889},
  year = {2020},
  publisher = {PMLR},
}
\endgroup
\end{document}